\documentclass[a4paper,fleqn]{cas-sc}

\IfFileExists{stix.sty}{}{\usepackage{lmodern}}
\usepackage{tikz}
\usepackage{bm}
\usetikzlibrary{arrows.meta,positioning,calc,fit}
\usepackage[numbers]{natbib}

 \newtheorem{theorem}{Theorem}
 \newtheorem{lemma}[theorem]{Lemma}
 \newdefinition{remark}{Remark}
 \newdefinition{proposition}{Proposition}
 \newproof{proof}{Proof}

\def\tsc#1{\csdef{#1}{\textsc{\lowercase{#1}}\xspace}}
\tsc{WGM}
\tsc{QE}
\tsc{EP}
\tsc{PMS}
\tsc{BEC}
\tsc{DE}

\newcommand{\RR}{\mathbb{R}}
\newcommand{\NN}{\mathbb{N}}
\newcommand{\PP}{\mathbb{P}}
\newcommand{\T}{\mathcal{T}}
\newcommand{\J}{\mathcal{J}}
\newcommand{\tr}{\mathsf{T}}

\begin{document}

\shorttitle{CR interpolation constant on tetrahedra}
\shortauthors{L. Jia, X. Liu}

\title [mode = title]{Sharper Lower Bounds for Laplace Eigenvalues in Three Dimensions via the Crouzeix–Raviart Interpolation Constant}

\tnotetext[1]{This work was supported by the Research Institute for Mathematical Sciences,
an International Joint Usage/Research Center located in Kyoto University.}

\tnotetext[2]{The second author was supported by JSPS KAKENHI Grant Numbers 26K22276, JP24K00538, and 26H02490. }

\author[1]{Lueling Jia}
\ead{lljia@sdnu.edu.cn}


\affiliation[1]{organization={School of Mathematics and Statistics, Shandong Normal University},
                postcode={250358},
                city={Jinan},
                state={Shandong Province},
                country={China}}

\author[2]{Xuefeng Liu}
\cormark[1]
\ead{xfliu@lab.twcu.ac.jp}
\cortext[cor2]{Corresponding author}


\affiliation[2]{organization={Department of Information and Sciences, Tokyo Woman’s Christian University},
                 postcode={167-8585},
                city={Suginami-ku},
                state={Tokyo},
                country={Japan}}

\begin{abstract}
We sharpen guaranteed lower bounds for Laplace eigenvalues on
three-dimensional domains by improving the Crouzeix--Raviart
interpolation estimate on tetrahedra.
Let $C(K)$ be the optimal constant in the $L^2$--$H^1$ estimate for
the interpolation error on a tetrahedron $K$ of diameter $h_K$.
We prove that the optimal uniform coefficient
$\kappa=\sup_K C(K)/h_K$ satisfies
$1/(2\pi)\le\kappa\le0.1598$, with a relative gap below $0.41\%$.
On a tetrahedral mesh with $h=\max_K h_K$, the standard projection
estimate therefore gives
$\lambda_k\ge\lambda_{h,k}/(1+(0.1598\,h)^2\lambda_{h,k})$,
where $\lambda_{h,k}$ is the $k$th Crouzeix--Raviart eigenvalue.
Replacing the previous coefficient $0.3311$ by $0.1598$ reduces the
correction term in the denominator by about $77\%$ on the same mesh.
We derive the lower bound for $\kappa$ from an explicit solution of
a one-dimensional constrained eigenvalue problem.
For the upper bound, affine stretching reduces the analysis to two
families of tetrahedra in which three longest edges form a star or
a path. Gram matrix comparisons and interval arithmetic certify the
bound over both families and show that the star family alone
determines the supremum. Whether $\kappa=1/(2\pi)$ remains open.
For the enriched Crouzeix--Raviart element, we also prove
$0.143057208\le\kappa_{\mathrm{ECR}}\le0.148450841$.
\end{abstract}

%


\ExplSyntaxOn
\bool_gset_true:N \g_stm_nologo_bool
\ExplSyntaxOff
\maketitle

\section{Introduction}\label{sec:intro}

To compute guaranteed lower bounds for Laplace eigenvalues on
three-dimensional domains, the Crouzeix--Raviart (CR) and enriched
Crouzeix--Raviart (ECR) methods require explicit bounds on the
interpolation error on each tetrahedron. We study the optimal
interpolation constants for both elements. Our estimates hold
uniformly over all tetrahedral shapes and can be used directly
in the eigenvalue estimate on a fixed mesh.

Let $K\subset\RR^3$ be a nondegenerate tetrahedron of diameter $h_K$.
The CR interpolant $\Pi_K:H^1(K)\to\PP_1(K)$ preserves the four face
averages~\cite{CrouzeixRaviart1973}. Let $C(K)$ be the least constant
such that
\begin{equation}\label{eq:CKdef-intro}
 \|u-\Pi_Ku\|_{0,K}\leq C(K)|u-\Pi_Ku|_{1,K},
 \qquad u\in H^1(K).
\end{equation}
The ECR interpolant $\Pi_K^{\mathrm{ECR}}$ also preserves the cell
average~\cite{HuMa2015,XieXieLiu2018}. We write $C_{\mathrm{ECR}}(K)$
for the optimal constant in~\eqref{eq:CKdef-intro} when
$\Pi_K^{\mathrm{ECR}}$ replaces $\Pi_K$. The CR error has zero mean on each face,
whereas the ECR error also has zero mean over $K$. These constraints
differ from the single volume-mean constraint in the classical
Poincar\'{e} inequality on convex domains~\cite{Bebendorf2003,PayneWeinberger1960}.

To see how the constants enter guaranteed eigenvalue bounds, let
$\lambda_k$ be the $k$th Laplace eigenvalue and let $\lambda_{h,k}$
be its CR approximation on a tetrahedral mesh $\mathcal T^h$.
The projection estimate of~\cite[Thm.~2.1]{Liu2015} gives
\begin{equation}\label{eq:projection-bound}
 \lambda_k\ge
 \frac{\lambda_{h,k}}{1+C_h^2\lambda_{h,k}},
 \qquad C_h=\max_{K\in\mathcal T^h} C(K).
\end{equation}
For the ECR method, the same estimate holds with the ECR eigenvalue
and $C_h=\max_{K\in\mathcal T^h}C_{\mathrm{ECR}}(K)$.
For either method, a smaller certified upper bound for $C_h$ gives
a sharper lower bound on the same mesh. Related approaches to
guaranteed eigenvalue enclosures appear in
\cite{CarstensenGedicke2014,LiuOishi2013}.

For the CR element, the estimates recalled in
\cite{Liu2015} are $C(K)=h_K/\pi$ in one dimension,
$C(K)\leq0.1893h_K$ for triangles, and
$C(K)\le 0.3804h_K$ for tetrahedra~\cite[Thm.~3.4]{Liu2015}.
Related analyses of triangular
interpolation constants appear in
\cite{KikuchiLiu2007,LiuKikuchi2010}.
For a simplex in $\RR^d$, $d\ge2$, Carstensen and Puttkammer
\cite[Thm.~2.1]{CarstensenPuttkammer2023} use
\cite[Lem.~A.1]{CarstensenZhaiZhang2020} to obtain
\[
 C(K)\le\kappa_1(d)h_K,\qquad
 \kappa_1(d)=\sqrt{\frac1{\pi^2}+\frac1{2d(d+1)(d+2)}}.
\]
This gives $\kappa_1(3)\approx0.3311$ and $\kappa_1(2)\approx0.3495$.

We define the optimal uniform coefficients by
\begin{equation}\label{eq:kappa-def}
 \kappa:=\sup_K\frac{C(K)}{h_K},\qquad
 \kappa_{\mathrm{ECR}}:=\sup_K\frac{C_{\mathrm{ECR}}(K)}{h_K},
\end{equation}
where both suprema range over all nondegenerate tetrahedra. We prove
\[
 \frac{1}{2\pi}\le\kappa\le0.1598,\qquad
 0.1430\le\kappa_{\mathrm{ECR}}\le0.1485.
\]
Thus the CR upper bound is less than half the previous value
$\kappa_1(3)$, and the ECR upper bound lies below even the CR lower
bound. With $h=\max_{K\in\mathcal T^h}h_K$, we may therefore use
$0.1598\,h$ for CR and $0.1485\,h$ for ECR in place of $C_h$
in~\eqref{eq:projection-bound}.

\subsection*{Outline of the analysis}

\begin{figure}[pos=!htbp]
\centering
\begin{tikzpicture}[
  >=Latex,
  execute at begin node={\hyphenpenalty=10000\exhyphenpenalty=10000\relax},
  every node/.style={font=\small},
  goal/.style={draw,rounded corners,fill=black!4,align=center,
               text width=6.8cm,inner sep=6pt},
  procbox/.style={draw,rounded corners,align=center,text width=3.75cm,
               minimum height=11mm,inner sep=4pt},
  outc/.style={draw,rounded corners,very thick,align=center,
               text width=3.75cm,minimum height=14mm,inner sep=4pt},
  analytic/.style={procbox,fill=blue!6},
  analyticOut/.style={outc,fill=blue!6,draw=blue!65!black},
  reduce/.style={procbox,fill=orange!10},
  reduceOut/.style={outc,fill=orange!10,draw=orange!75!black},
  cert/.style={procbox,fill=green!8},
  certOut/.style={outc,fill=green!8,draw=green!45!black},
  result/.style={draw,rounded corners,very thick,align=flush left,
                 text width=13.4cm,inner sep=7pt},
  flow/.style={-{Latex[length=2.6mm,width=2mm]},line width=.9pt,
               shorten >=1pt,shorten <=1pt,rounded corners=2.5pt},
  neutral flow/.style={flow,draw=black!55},
  analytic flow/.style={flow,draw=blue!65!black},
  reduce flow/.style={flow,draw=orange!75!black},
  cert flow/.style={flow,draw=green!45!black},
]
\node[goal] (goal) at (0,0)
  {\textbf{Objective}\quad determine or tightly enclose
   $\displaystyle\kappa=\sup_{h_K=1}C(K)$};
\coordinate (bus1) at (0,-0.95);

\node[analytic] (L1) at (-5,-2.0)
  {weighted 1-D problem:\\$\lambda^{*}=4\pi^{2}$};
\node[analytic] (L2) at (-5,-4.0)
  {trial function $v=g^{*}\!\circ\ell$\\on every tetrahedron};
\node[analyticOut] (L3) at (-5,-6.0)
  {$\displaystyle\kappa\ge\frac1{2\pi}$\\[1pt]\footnotesize unconditional};

\node[reduce] (M1) at (0,-2.0)
  {Affine stretch that\\preserves or raises $C(K)$};
\node[reduce] (M2) at (0,-4.0)
  {reduced families $\mathcal S,\mathcal P$:\\3 parameters each};
\node[reduceOut] (M3) at (0,-6.0)
  {Gram-box comparison\\[1pt]\footnotesize propagates reference bounds};

\node[cert] (R1) at (5,-2.0)
  {interval bounds at\\344 reference shapes};
\node[cert] (R2) at (5,-4.0)
  {adaptive box covers\\of $\mathcal S$ and $\mathcal P$};
\node[certOut] (R3) at (5,-6.0)
  {$S^{*}\!\le\!0.1598$,\\[1pt]$P^{*}\!\le\!0.155$};

\coordinate (bus2) at (0,-7.3);
\node[result] (final) at (0,-9.15)
  {\textbf{Conclusions}\\[2pt]
   {\color{blue!65!black}$\bullet$}\ analytic lower bound
     $C(K)\ge H(K)/(2\pi)$ for every $K$, hence $\kappa\ge1/(2\pi)$\\[0.5pt]
   {\color{orange!75!black}$\bullet$}\ shape reduction to $\mathcal S\cup\mathcal P$ and a
     Gram-box criterion valid on any parameter box\\[0.5pt]
   {\color{green!45!black}$\bullet$}\ computer-assisted enclosure
     $1/(2\pi)\le\kappa\le0.1598$,\\
     \hspace*{1em}and $\kappa=S^{*}$ since $P^{*}\le0.155<1/(2\pi)\le S^{*}$\\[3pt]
   \textit{\footnotesize Whether $\kappa=1/(2\pi)$ remains open.}};

\draw[neutral flow,-] (goal.south) -- (bus1);
\draw[analytic flow] (bus1) -| (L1.north);
\draw[reduce flow]   (bus1) -- (M1.north);
\draw[cert flow]     (bus1) -| (R1.north);

\draw[analytic flow] (L1.south) -- (L2.north);
\draw[analytic flow] (L2.south) -- (L3.north);
\draw[reduce flow]   (M1.south) -- (M2.north);
\draw[reduce flow]   (M2.south) -- (M3.north);
\draw[cert flow]     (R1.south) -- (R2.north);
\draw[cert flow]     (R2.south) -- (R3.north);

\draw[analytic flow,-] (L3.south) |- (bus2);
\draw[reduce flow,-]   (M3.south) -- (bus2);
\draw[cert flow,-]     (R3.south) |- (bus2);
\draw[neutral flow]    (bus2) -- (final.north);
\end{tikzpicture}
\caption{Bounds for the CR coefficient. The left branch gives the
analytic lower bound. The center branch reduces the shape space and
compares Gram matrices. The right branch uses interval arithmetic
to extend the reference bounds to both families.}
\label{fig:workflow}
\end{figure}
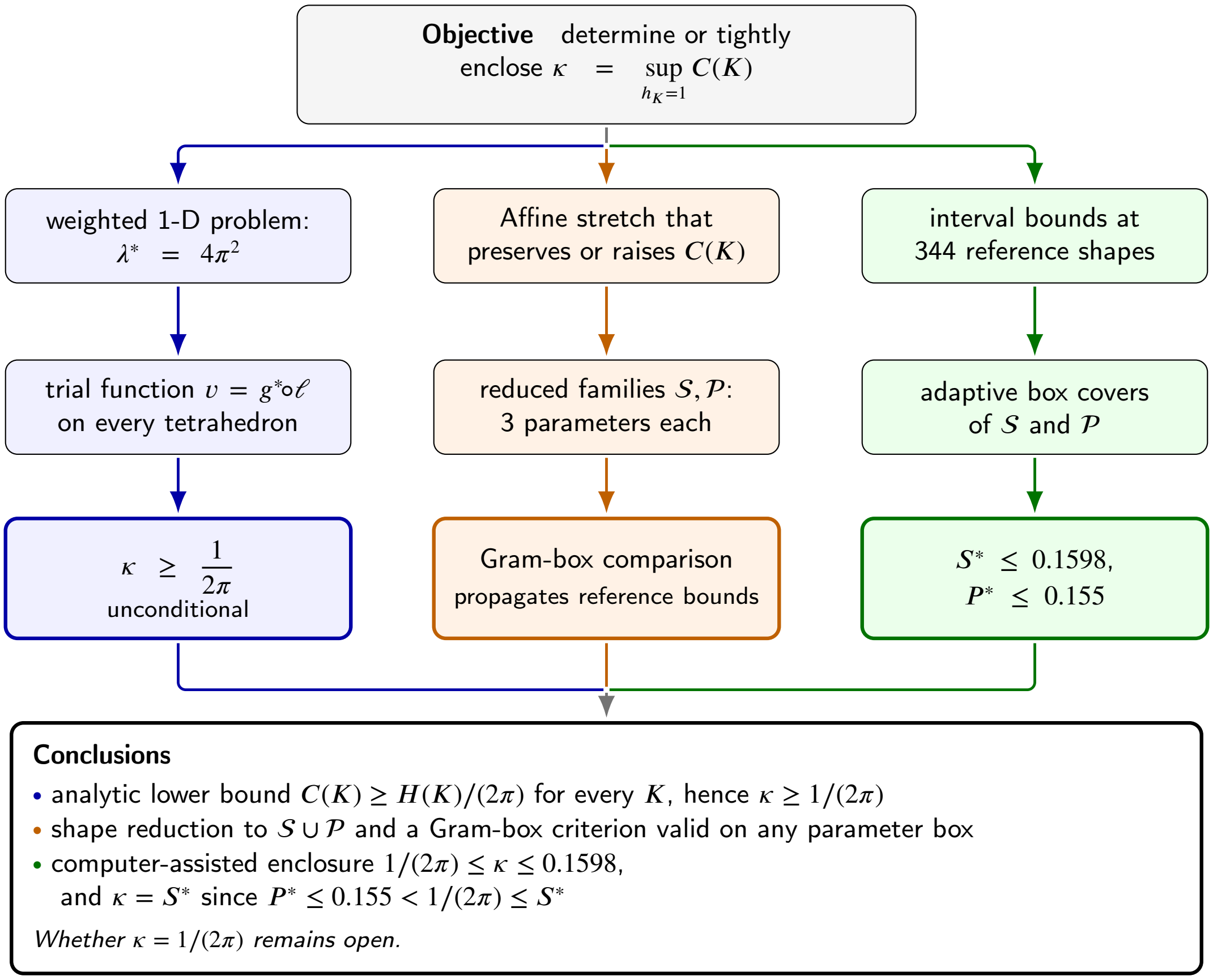

Figure~\ref{fig:workflow} summarizes the analysis for the CR element.
For the lower bound, we solve a weighted one-dimensional problem with
least eigenvalue $4\pi^2$ and minimizer
$g^*(s)=\sin(2\pi s)/s$.  Composing this function with an affine height
coordinate produces an admissible trial function on every tetrahedron
and yields the unconditional estimates
\begin{equation}\label{eq:intro-lower}
 C(K)\geq\frac{\max\limits_A H_A}{2\pi},\qquad
 \kappa\geq\frac{1}{2\pi},
\end{equation}
where $H_A$ is the altitude from a vertex $A$ to its opposite face and
$H(K)=\max_A H_A$.  
A collapsing star family has altitude-to-diameter ratio tending to one.
This sequence yields the stated lower bound for $\kappa$.

For the upper bound, affine stretching reduces the supremum over
the five-dimensional space of unit-diameter tetrahedra to the larger
of the suprema over two three-parameter families. In each family,
three maximal edges with linearly independent edge vectors form
a star or a path. Generalized eigenvalues of the corresponding Gram
matrices compare nearby tetrahedra. Comparisons at the eight corners
of a box in Gram coordinates bound $C(K)$ for every feasible shape
in that box. We use two complementary discretizations. A
conforming polynomial method bounds $C(K)$ from below, and a
CR method on a submesh gives an upper bound via~\eqref{eq:projection-bound}.
The shape reduction and Gram matrix comparison also apply to the
ECR element because affine maps preserve the additional zero-mean
condition on the cell.

Section~\ref{sec:prelim} gives the variational characterization of
$C(K)$ and the affine comparison estimate. Sections~\ref{sec:needle}
and~\ref{sec:reduction-sec} establish the lower bound and reduce the
shape space, respectively. Section~\ref{sec:three-parameter} develops
the Gram matrix comparison. Section~\ref{sec:results} presents the
certified bounds for both elements, including the ECR extension in
Section~\ref{sec:ecr-extension}.


\section{Problem formulation and affine comparison}\label{sec:prelim}

Let $\Omega\subset\RR^d$, $d\in\{1,2,3\}$, be a bounded polytopal domain.
We write $\|\cdot\|_{0,\Omega}$ for the $L^2(\Omega)$ norm and
$|\cdot|_{1,\Omega}$ for the $H^1(\Omega)$ seminorm. The diameter
$h_K$ of a simplex $K$ is the length of its longest edge.
For $M\in\NN_0=\{0,1,2,\ldots\}$, let $\PP_M(\Omega)$ denote
the polynomials of total degree at most $M$ on $\Omega$.

For a real symmetric matrix $G$, we write $G\succ0$ for positive
definiteness and $G\succeq0$ for positive semidefiniteness.
We write $G\preceq H$ if $H-G\succeq0$. We identify vertices with
their coordinate vectors and use $\tr$ as a superscript for transposition.
\subsection{The constant \texorpdfstring{$C(K)$}{C(K)} on a tetrahedral element}\label{sec:CK}

For a tetrahedron $K$ with faces $F_1,\ldots,F_4$, the CR interpolant
is characterized by
\begin{align*}
  \Pi_Ku\in\PP_{1}(K),
  \qquad \int_{F_{i}}(\Pi_Ku-u)\,ds=0,\quad i=1,2,3,4 .
\end{align*}
Because $\Pi_K$ reproduces affine functions, the optimal constant
in~\eqref{eq:CKdef-intro} may be written as
\begin{align}\label{CK_value}
  C(K)=\sup_{v\in H^{1}(K)\setminus\PP_{1}(K)}
       \frac{\|v-\Pi_Kv\|_{0,K}}{|v-\Pi_Kv|_{1,K}}
      =\sup_{v\in V_{F}(K)\setminus\{0\}}\frac{\|v\|_{0,K}}{|v|_{1,K}},
\end{align}
where
\begin{align}\label{eq:VF}
  V_{F}(K)=\Bigl\{\,v\in H^{1}(K)\ :\
     \int_{F_{i}}v\,ds=0,\ i=1,2,3,4 \,\Bigr\}.
\end{align}
Indeed, $v\mapsto v-\Pi_Kv$ maps $H^{1}(K)$ onto $V_{F}(K)$ and acts as the
identity on $V_F(K)$. The associated constrained Laplace eigenproblem
is to find $u\in V_F(K)\setminus\{0\}$ and $\lambda(K)>0$ such that
\begin{align}\label{eigen_VF}
  \int_{K}\nabla u\cdot\nabla v\,dx
  =\lambda(K)\int_{K}uv\,dx,\qquad \forall\, v\in V_{F}(K).
\end{align}
Writing $\lambda_{1}(K)\le\lambda_{2}(K)\le\cdots$ for the eigenvalues
of~\eqref{eigen_VF}, we have
\begin{align}\label{eq:C-lambda}
  C(K)=\lambda_{1}(K)^{-1/2}.
\end{align}
The compact embedding $H^1(K)\hookrightarrow L^2(K)$ ensures that
the minimum is attained. The four face constraints exclude nonzero
constants, so $\lambda_1(K)>0$.

\subsection{Behavior of \texorpdfstring{$C(K)$}{C(K)} under affine transformations}\label{sec:affine}

Let $\Phi$ be an invertible affine map,
\begin{align}\label{eq:affine}
  \bm x'=\Phi\bm x= W\bm x+\bm b,
  \qquad W\in\RR^{3\times3}\ \text{invertible},\ \bm b\in\RR^{3},
\end{align}
and write $K'=\Phi K$.  The Jacobian of $\Phi$ is the constant matrix $W$.

\begin{lemma}\label{lem:affine}
Let $\sigma_{\min}(W)\le\sigma_{\mathrm{mid}}(W)\le\sigma_{\max}(W)$ be the
singular values of $W$.  Then
\begin{align}\label{CK_bounds}
  \sigma_{\min}(W)\,C(K)\ \le\ C(K')\ \le\ \sigma_{\max}(W)\,C(K).
\end{align}
In particular, for $W=tI$ and $\bm b=\bm 0$ with $t>0$,
\begin{align}\label{scaling}
  C(K')=t\,C(K).
\end{align}
\end{lemma}

\begin{proof}
Let $F_i'=\Phi F_i$. For $v\in H^1(K)$, define
$v'(\bm x')=v(\Phi^{-1}\bm x')$ on $K'$.
The surface measures on $F_{i}$ and $F_{i}'$ are proportional with a
constant factor $c_{i}>0$ depending only on $W$ and on the face, whence
\begin{align*}
  \int_{F_{i}'}v'\,ds'=c_{i}\int_{F_{i}}v\,ds .
\end{align*}
Therefore $v\mapsto v'$ maps $V_{F}(K)$ bijectively onto $V_{F}(K')$, showing that the
face-mean constraints are preserved by affine maps.  A change of variables
gives
\begin{align*}
  \|v'\|_{0,K'}^{2}=|\det W|\,\|v\|_{0,K}^{2},
  \qquad
  |v'|_{1,K'}^{2}=|\det W|\int_{K}\bigl|W^{-\tr}\nabla v\bigr|^{2}dx .
\end{align*}
Since the singular values of $W^{-\tr}$ are
$\sigma_{\max}(W)^{-1}\le\sigma_{\mathrm{mid}}(W)^{-1}\le\sigma_{\min}(W)^{-1}$,
we have pointwise
$\sigma_{\max}(W)^{-2}|\nabla v|^{2}\le|W^{-\tr}\nabla v|^{2}
 \le\sigma_{\min}(W)^{-2}|\nabla v|^{2}$, and hence
\begin{align}\label{eq:semi-two-sided}
  \frac{|\det W|}{\sigma^{2}_{\max}(W)}\,|v|_{1,K}^{2}
  \ \le\ |v'|_{1,K'}^{2}\ \le\
  \frac{|\det W|}{\sigma^{2}_{\min}(W)}\,|v|_{1,K}^{2}.
\end{align}
Combining the two displays, for every $v\in V_{F}(K)\setminus\{0\}$,
\begin{align*}
  \sigma_{\min}^{2}(W)\,\frac{\|v\|_{0,K}^{2}}{|v|_{1,K}^{2}}
  \ \le\ \frac{\|v'\|_{0,K'}^{2}}{|v'|_{1,K'}^{2}}
  \ \le\ \sigma_{\max}^{2}(W)\,\frac{\|v\|_{0,K}^{2}}{|v|_{1,K}^{2}} .
\end{align*}
Taking suprema and using the bijection between $V_F(K)$ and $V_F(K')$
gives~\eqref{CK_bounds} by~\eqref{CK_value}. For $W=tI$, all singular
values equal $t$, which proves~\eqref{scaling}.
\end{proof}

By~\eqref{scaling}, $C$ is positively homogeneous of degree one.
We may therefore normalize the diameter to obtain
\begin{align}\label{eq:normalize}
  \sup_{K}\frac{C(K)}{h_{K}}=\sup_{h_{K}=1}C(K)=\kappa,
\end{align}
and consequently $C(K)\le\kappa h_{K}$ for a tetrahedron of any size.

\section{A lower bound for \texorpdfstring{$\kappa$}{kappa}}\label{sec:needle}

We solve a one-dimensional constrained variational problem and use
its minimizer to construct a trial function on each tetrahedron.
The resulting lower bound for $C(K)$ yields $\kappa\ge1/(2\pi)$.

\subsection{A one-dimensional constrained problem}\label{sec:1dproblem}

For a function $g$ on $(0,1)$, set $u(s)=s g(s)$. Define
\begin{equation}\label{eq:H-space}
 H:=\{g:u\in H^1(0,1),\ u(0)=0\},\qquad
 H_D:=\{g\in H:g(1)=0\}.
\end{equation}
For every $g\in H$, Hardy's inequality gives $\|u/s\|_{L^2(0,1)}\le 2\|u'\|_{L^2(0,1)}$ and hence $g=u/s\in L^2(0,1)$.
Moreover, $g$ is weakly differentiable on $(0,1)$ and satisfies $sg'=u'-u/s\in L^2(0,1)$.
Thus, both the weighted norm
\begin{align*}
\|g\|_H^2
:=\int_0^1 s^2\bigl(|g|^2+|g'|^2\bigr)\,ds,
\end{align*}
and the trace $g(1):=u(1)$ are well defined.

The map $Tg=sg$ is an isometric isomorphism from $H_D$ onto
$H_0^1(0,1)$ with its usual $H^1$ norm. Indeed, $u\in H_0^1(0,1)$
implies $g=u/s\in H_D$, and conversely the trace conditions
give $sg\in H_0^1(0,1)$ for every $g\in H_D$.
Since $u(0)=0$, we have
\begin{align*}
\frac{|u(s)|^2}{s}
\le \int_0^s |u'(t)|^2\,dt
\longrightarrow 0,
\qquad (s\rightarrow 0^+).
\end{align*}
Integrating the identity
\begin{align*}
s^2|g'|^2
=|u'|^2-\left(\frac{|u|^2}{s}\right)',
\end{align*}
over $(\varepsilon,1)$, letting $\varepsilon\rightarrow0^+$,
and using $u(1)=0$, we obtain
\begin{equation}\label{eq:transform-energy}
\int_0^1 s^2|g|^2\,ds=\int_0^1 |u|^2\,ds,
\qquad
\int_0^1 s^2|g'|^2\,ds=\int_0^1 |u'|^2\,ds,
\end{equation}
which establish the claimed isometric isomorphism.

\medskip

Let $Y:=\{g \in H_D :  \int_{0}^{1}sg\,ds=0\}$.
Consider the constrained Rayleigh quotient
\begin{equation}\label{eq:limit-problem}
  \lambda^{*}:=\inf\left\{
   \frac{{\int_{0}^{1}s^{2}(g')^{2}\,ds} }
    {    {\int_{0}^{1}s^{2}g^{2}\,ds}}
    \ :\ g\in Y  \setminus\{0\} \right\}.
\end{equation}
Lemma~\ref{lem:cone} relates the conditions $g(1)=0$ and
$\int_0^1sg\,ds=0$ to the four face constraints in~\eqref{eq:VF}.

\begin{proposition}\label{prop:needle}
The infimum in \eqref{eq:limit-problem} is attained and
\begin{equation}\label{eq:needle-value}
  \lambda^{*}=4\pi^{2},
  \qquad
  g^{*}(s)=\frac{\sin(2\pi s)}{s}.
\end{equation}
The minimizer is unique up to scalar multiples.  Moreover
\begin{equation}\label{eq:gstar-integrals}
  \int_{0}^{1}s^{2}(g^{*})^{2}\,ds=\frac12,
  \qquad
  \int_{0}^{1}s^{2}\bigl((g^{*})'\bigr)^{2}\,ds=2\pi^{2}.
\end{equation}
\end{proposition}

\begin{proof}
Define $X:=\{u \in H^1_0(0,1) :  \int_{0}^{1}u(s)\,ds=0\}$.
By~\eqref{eq:transform-energy}, the map $T$ sends $Y$ onto $X$, and
\[
 \lambda^*=\inf_{u\in X\setminus\{0\}}
 \frac{\|u'\|_{L^2(0,1)}^2}{\|u\|_{L^2(0,1)}^2}.
\]
For $u\in X$, let
\begin{align*}
c_n:=\int_0^1u(s)e^{-2\pi i n s}\,ds,
\qquad n\in\mathbb Z,
\end{align*}
be its periodic Fourier coefficients. The zero-mean condition gives
$c_0=0$, while $u(0)=u(1)$ implies, by integration by parts,
\begin{align*}
\int_0^1u'(s)e^{-2\pi i n s}\,ds=2\pi i n c_n.
\end{align*}
Hence Parseval's identity yields
\begin{align*}
\int_0^1|u'|^2\,ds
=
4\pi^2\sum_{n\ne0}n^2|c_n|^2
\ge
4\pi^2\sum_{n\ne0}|c_n|^2
=
4\pi^2\int_0^1|u|^2\,ds.
\end{align*}
Equality holds if and only if $c_n=0$ for $|n|\ge2$, that is,
\begin{align*}
u(s)=a\cos(2\pi s)+b\sin(2\pi s).
\end{align*}
Since $u(0)=0$, we must have $a=0$. Conversely,
$u^*(s)=\sin(2\pi s)$ belongs to $X$ and attains equality.
Therefore the infimum is attained with $\lambda^*=4\pi^2$, and
every nonzero minimizer is a scalar multiple of $u^*$.
Transforming back gives $g^*(s)={\sin(2\pi s)}/{s}$, $0<s<1$, with uniqueness up to nonzero scalar multiples.
\end{proof}

\subsection{A lower bound valid for every tetrahedron}\label{sec:lowerbound}

We now compose $g^*$ with an affine height coordinate on $K$.
Slicing the tetrahedron parallel to one face reduces the volume and
surface integrals to the weighted integrals in~\eqref{eq:limit-problem}.

\begin{lemma}\label{lem:cone}
Let $K$ be a nondegenerate tetrahedron with vertices $A,P_{1},P_{2},P_{3}$ and
 let $F_{0}=P_{1}P_{2}P_{3}$ be the face opposite $A$. Define
\begin{equation}\label{eq:height}
  H_{A}:=\operatorname{dist}\bigl(A,\operatorname{aff}F_{0}\bigr),
\end{equation}
as the corresponding height.  Let $\ell$ be the affine function defined on  $K$  with
$\ell(A)=0$ and $\ell|_{F_0}\equiv1$. For $g\in C^{1}([0,1])$ set
$v:=g\circ\ell$.  Then $v\in C^{1}(K)$ and
\begin{align}
  \int_{K}v^{2}\,dx&=|F_{0}|\,H_{A}\int_{0}^{1} s^{2} g^{2}\,ds,
  &\int_{K}|\nabla v|^{2}\,dx&=\frac{|F_{0}|}{H_{A}}\int_{0}^{1} s^{2} (g')^{2}\,ds,
  \label{eq:cone-vol}\\
  \int_{F_{0}}v\,dS&=|F_{0}|\,g(1),
  &\int_{F_{i}}v\,dS&=2\,|F_{i}|\int_{0}^{1}sg\,ds,\quad i=1,2,3,
  \label{eq:cone-surf}
\end{align}
where $F_{1},F_{2},F_{3}$ are the three faces containing $A$.
\end{lemma}

\begin{proof}
The level set $\{\ell=s\}\cap K$ is a copy of $F_0$ scaled by $s$,
so its area is $s^2|F_0|$.
Moreover $|\nabla\ell|=H_A^{-1}$.
The coarea formula gives \eqref{eq:cone-vol}.  On each lateral face,
the corresponding level segment has length proportional to $s$, hence
its surface measure contributes the weight $s$.  Normalizing with
$g\equiv1$ gives the factor $2|F_i|$ in \eqref{eq:cone-surf}.

\end{proof}

Combining Lemma~\ref{lem:cone} with Proposition~\ref{prop:needle}
gives a lower bound for $C(K)$.

\begin{theorem}\label{thm:lower}
Let $K$ be a nondegenerate tetrahedron and let $A$ be any of its vertices,
with height $H_{A}$ as in \eqref{eq:height}.  Then
\begin{equation}\label{eq:thm-lower}
  C(K)\ \ge\ \frac{H_{A}}{2\pi},
  \qquad\text{and hence}\qquad
  C(K)\ \ge\ \frac{H(K)}{2\pi},
  \quad H(K):=\max_{A\text{ a vertex of }K}H_{A}.
\end{equation}
\end{theorem}

\begin{proof}
Let $v:=g^{*}\circ\ell$ with $g^{*}$ from \eqref{eq:needle-value} and
$\ell$ as in Lemma~\ref{lem:cone}. The power series of $\sin(2\pi s)$
shows that $g^*$ extends smoothly to $s=0$ with $g^*(0)=2\pi$.
In particular, $g^*(s)=\phi(s^2)$ for an entire function $\phi$, so
$v=\phi(\ell^2)$ is smooth even at the vertex $A$.
Since $g^*(1)=0$ and $\int_0^1s g^*(s)\,ds=0$,
\eqref{eq:cone-surf} gives $v\in V_F(K)\setminus\{0\}$.
Using~\eqref{CK_value}, \eqref{eq:cone-vol} and~\eqref{eq:gstar-integrals},
we obtain
\begin{equation*}
  C(K)^{2}\ \ge\ \frac{\|v\|_{0,K}^{2}}{|v|_{1,K}^{2}}
  =H_{A}^{2}\,
   \frac{\displaystyle\int_{0}^{1}(g^{*})^{2}s^{2}ds}
        {\displaystyle\int_{0}^{1}\bigl((g^{*})'\bigr)^{2}s^{2}ds}
  =H_{A}^{2}\,\frac{1/2}{2\pi^{2}}
  =\frac{H_{A}^{2}}{4\pi^{2}} .
\end{equation*}
Taking square roots gives the first inequality in \eqref{eq:thm-lower}, and
maximizing over the four vertices gives the second.
\end{proof}

\begin{remark}
The bound~\eqref{eq:thm-lower} holds for every tetrahedron.
For each nondegenerate $K$ we have $H(K)<h_K$, but $H(K)/h_K$
can approach one along a degenerating sequence.
Let $\omega\subset\RR^2$ be an equilateral triangle whose vertices lie on
the unit circle centered at the origin. For $\varepsilon>0$, let
\begin{equation}\label{eq:Teps}
  T_{\varepsilon}:=\operatorname{conv}\!\left(
    \{(0,0,0)\}\cup\{(1,\varepsilon q):q\ \text{is a vertex of}\ \omega\}\right),
\end{equation}
where $\varepsilon$ scales the base triangle. The apex $A$ is at
the origin and $H_A=1$. The three edges from $A$ have length
$\sqrt{1+\varepsilon^2}$ and the base edges have length $\sqrt{3}\,\varepsilon$.
Hence
$h_{T_{\varepsilon}}=\sqrt{1+\varepsilon^{2}}$ whenever
$\varepsilon\le1/\sqrt{2}$.  By Theorem~\ref{thm:lower} and the homogeneity
\eqref{scaling},
\begin{equation*}
  \kappa\ \ge\ \frac{C(T_{\varepsilon})}{h_{T_{\varepsilon}}}
   \ge \frac{1}{2\pi\sqrt{1+\varepsilon^{2}}}
  \ \xrightarrow[\ \varepsilon\to 0^{+}\ ]{}\ \frac{1}{2\pi}.
\end{equation*}
\end{remark}

\section{Reduction of the shape parameter space}\label{sec:reduction-sec}

The four vertices of a tetrahedron have twelve coordinates.
Translations and rotations remove six degrees of freedom, and
normalization by~\eqref{scaling} removes one more. We reduce the
resulting five-dimensional shape space to two three-parameter
families without changing the supremum of $C(K)$ at unit diameter.

\subsection{Reduction to three maximal edges}\label{sec:reduction}

Every tetrahedron of unit diameter has at least one edge of length
one. We call such edges \emph{maximal}. Proposition~\ref{prop:reduction}
shows that it suffices to consider tetrahedra with three linearly
independent maximal edge vectors. The corresponding edges either
meet at one vertex (the \emph{star family} $\mathcal S$) or form an
open chain (the \emph{path family} $\mathcal P$). These families
overlap. Section~\ref{sec:coords} gives three parameters for each.

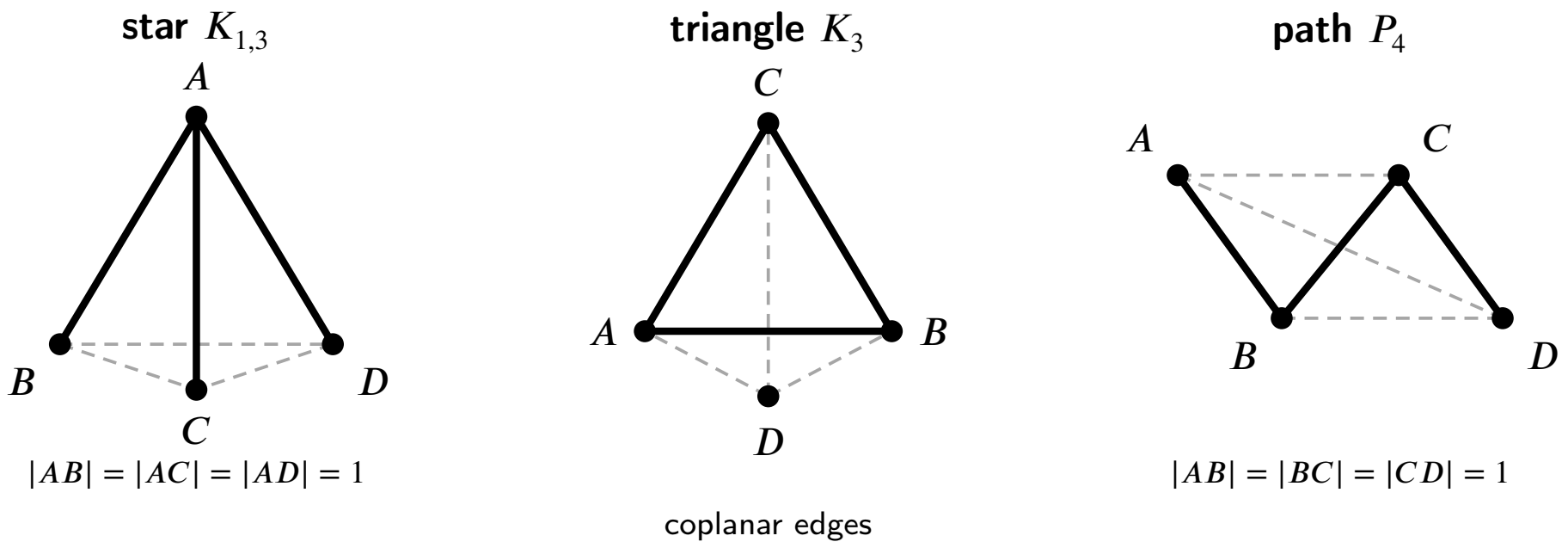
\begin{figure}[pos=!htbp]
\centering
\begin{tikzpicture}[
  vertex/.style={circle,fill=black,inner sep=1.7pt,label distance=3pt},
  maxedge/.style={line width=1.6pt},
  otheredge/.style={gray!70,densely dashed,line width=.7pt},
  panel/.style={font=\small\bfseries,align=center}
]
\begin{scope}[xshift=-4.4cm]
  \coordinate (sA) at (0,1.0);
  \coordinate (sB) at (-1.05,-.75);
  \coordinate (sC) at (0,-1.10);
  \coordinate (sD) at (1.05,-.75);
  \draw[otheredge] (sB)--(sC)--(sD)--(sB);
  \draw[maxedge] (sA)--(sB) (sA)--(sC) (sA)--(sD);
  \node[vertex,label=above:$A$] at (sA) {};
  \node[vertex,label=below left:$B$] at (sB) {};
  \node[vertex,label=below:$C$] at (sC) {};
  \node[vertex,label=below right:$D$] at (sD) {};
  \node[panel] at (0,1.65) {star $K_{1,3}$};
  \node[font=\scriptsize,align=center] at (0,-1.75)
    {$|AB|=|AC|=|AD|=1$};
\end{scope}
\begin{scope}
  \coordinate (tA) at (-.95,-.65);
  \coordinate (tB) at (.95,-.65);
  \coordinate (tC) at (0,.95);
  \coordinate (tD) at (0,-1.15);
  \draw[otheredge] (tD)--(tA) (tD)--(tB) (tD)--(tC);
  \draw[maxedge] (tA)--(tB)--(tC)--(tA);
  \node[vertex,label=left:$A$] at (tA) {};
  \node[vertex,label=right:$B$] at (tB) {};
  \node[vertex,label=above:$C$] at (tC) {};
  \node[vertex,label={[label distance=1pt]below:$D$}] at (tD) {};
  \node[panel] at (0,1.65) {triangle $K_3$};
  \node[font=\scriptsize,align=center,text width=2.7cm] at (0,-2.15)
    {coplanar edges};
\end{scope}
\begin{scope}[xshift=4.4cm]
  \coordinate (pA) at (-1.25,.55);
  \coordinate (pB) at (-.45,-.55);
  \coordinate (pC) at (.45,.55);
  \coordinate (pD) at (1.25,-.55);
  \draw[otheredge] (pA)--(pC) (pA)--(pD) (pB)--(pD);
  \draw[maxedge] (pA)--(pB)--(pC)--(pD);
  \node[vertex,label=above left:$A$] at (pA) {};
  \node[vertex,label=below left:$B$] at (pB) {};
  \node[vertex,label=above right:$C$] at (pC) {};
  \node[vertex,label=below right:$D$] at (pD) {};
  \node[panel] at (0,1.65) {path $P_4$};
  \node[font=\scriptsize,align=center] at (0,-1.75)
    {$|AB|=|BC|=|CD|=1$};
\end{scope}
\end{tikzpicture}
\caption{The three possible configurations of three maximal edges.
Thick edges have unit length. A triangle lies in a single face,
whereas the edge vectors of a star or path span $\RR^3$.
Dashed edges may also have unit length, so a tetrahedron can
belong to both families.}
\label{fig:star-path-graphs}
\end{figure}

Let $K$ be a nondegenerate tetrahedron with vertices
$A,B,C,D$.  We state three elementary properties of $K$.
Each follows from the affine independence of the vertices, that is,
from the nonvanishing of
\begin{align*}
 6\,\operatorname{vol}(K)=\bigl|\det ( \overrightarrow{AB},\,\overrightarrow{AC},\,\overrightarrow{AD} )\bigr|.
\end{align*}

\emph{(i) The six edge vectors span $\RR^{3}$.}  Indeed
$\overrightarrow{AB},\,\overrightarrow{AC},\,\overrightarrow{AD}$ already form a basis.

\emph{(ii) Vectors along any two distinct edges are linearly independent.}
If $\overrightarrow{AB}$ and $\overrightarrow{AC}$ were parallel,
then $A,B,C$ would be collinear. For opposite edges, parallelism
would give $\overrightarrow{CD}=\mu\overrightarrow{AB}$ for some
scalar $\mu$, hence
$\overrightarrow{AD}=\overrightarrow{AC}+\mu\overrightarrow{AB}$.
In either case the determinant would vanish.

\emph{(iii) The edge vectors of any spanning tree form a basis of $\RR^3$.}
For the star rooted at $A$, this follows from (i). For the path
$A$--$B$--$C$--$D$, we have
 \begin{align*}
 ( \overrightarrow{AB},\,\overrightarrow{BC},\,\overrightarrow{CD} )=
 ( \overrightarrow{AB},\,\overrightarrow{AC},\,\overrightarrow{AD})\begin{pmatrix}
 1 & -1 &0\\
 0 & 1 & -1\\
 0 & 0 & 1\\
 \end{pmatrix},
 \end{align*}
and the change-of-basis matrix is invertible.

\begin{proposition}\label{prop:reduction}
Let $\mathcal{T}_{1}$ be the set of nondegenerate tetrahedra of unit
diameter and let $\mathcal{S},\mathcal{P}\subset\mathcal{T}_{1}$ be the star
and path families, respectively.  Then
\begin{equation}\label{eq:reduction}
  \sup_{K\in\mathcal{T}_{1}}C(K)
  \;=\;\max\Bigl\{\,\sup_{K\in\mathcal{S}}C(K),
                  \ \sup_{K\in\mathcal{P}}C(K)\,\Bigr\}.
\end{equation}
\end{proposition}

\begin{figure}[pos=!htbp]
\centering
\includegraphics[width=0.8\linewidth]{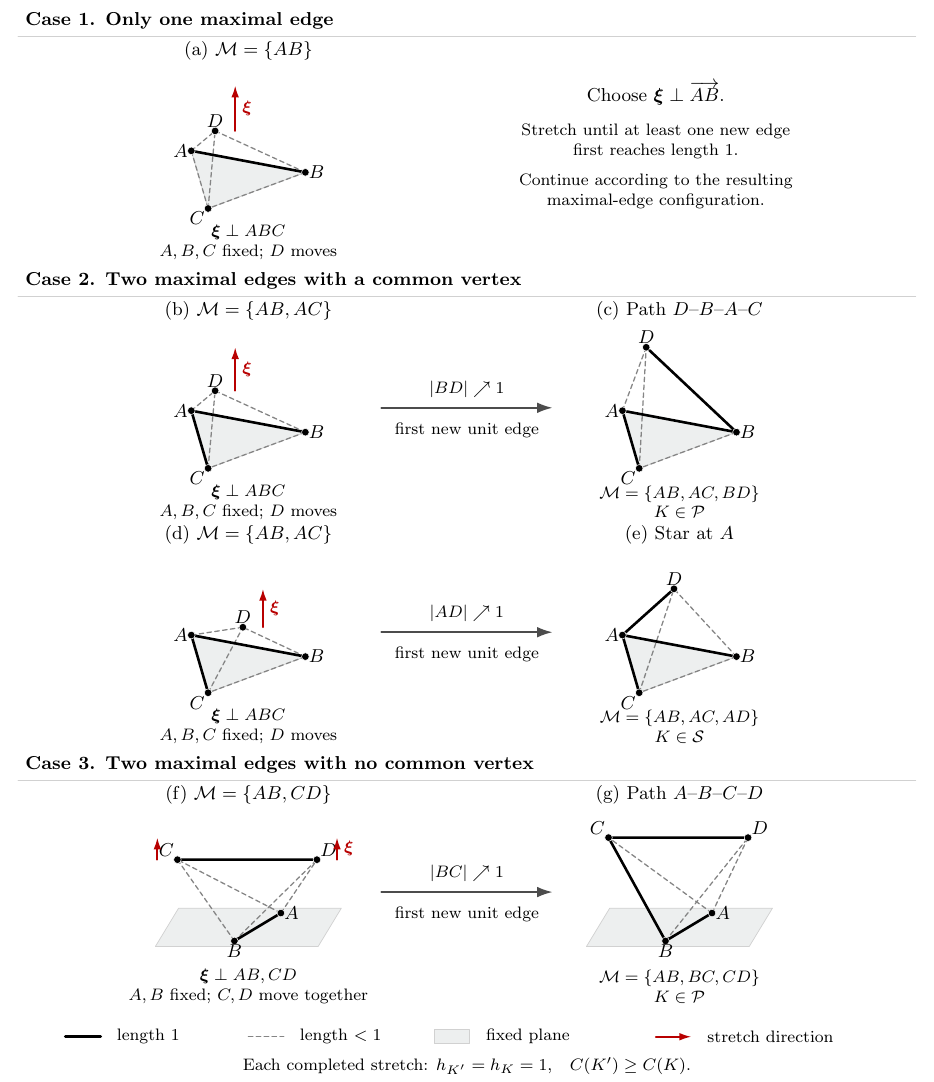}
\caption{Three cases in the reduction argument of
Proposition~\ref{prop:reduction}. Thick edges have length $1$;
dashed edges are shorter. The drawings are oblique projections.
Red arrows indicate the stretch direction $\bm\xi$, and shading marks
the fixed plane. (a) A representative stretch with exactly one maximal
edge, $AB$. (b)--(e) Starting with the two incident maximal edges
$AB,AC$, the example (b) reaches $|BD|=1$ first, giving the path
$D$--$B$--$A$--$C$ in (c). The example (d) reaches $|AD|=1$
first, giving a star at $A$ in (e). In (a), (b) and (d), the plane
$ABC$ is fixed and $D$ moves along its normal. (f), (g) Starting with
the two disjoint maximal edges $AB,CD$, the fixed plane contains $AB$
and is parallel to $CD$. The vertices $C,D$ move together along its
normal until $|BC|=1$, producing the path $A$--$B$--$C$--$D$.
Each completed stretch preserves the unit diameter and does not
decrease $C(K)$.}
\label{fig:reduction-example}
\end{figure}

For $K\in\mathcal T_1$, let $\mathcal M(K)$ be the set of maximal
edges. If their vectors span a line or a plane, we stretch $K$ in an
orthogonal direction until another edge becomes maximal. This
procedure produces a tetrahedron in $\mathcal S\cup\mathcal P$
with an interpolation constant at least as large as $C(K)$.
It does not require the supremum to be attained.
Figure~\ref{fig:reduction-example} illustrates the one-edge case and
the two incidence patterns for exactly two maximal edges.

\begin{proof}
\emph{Step 1. Construction of the stretch.}
Suppose that the maximal edge vectors do not span $\RR^3$.
Choose a unit vector $\bm\xi$ orthogonal to all of them.
For $t\ge1$, define
\begin{equation}\label{eq:stretch}
  \Phi^{\bm\xi}_{t}=I+(t-1)\,\bm\xi\bm\xi^{\tr},\qquad
  \Phi^{\bm\xi}_{t}\bm x=t\,(\bm x\cdot\bm\xi)\,\bm\xi+\bm x_{\perp},
  \quad\text{where }\bm x=(\bm x\cdot\bm\xi)\,\bm\xi+\bm x_{\perp},\
  \bm x_\perp\perp\bm\xi .
\end{equation}
This map multiplies the component along $\bm\xi$ by $t$ and fixes
the orthogonal plane. Its singular values are $t,1,1$.
In Figure~\ref{fig:reduction-example}(b), we take the origin at $A$
and choose $\bm\xi$ normal to the plane $ABC$. The vertices $A,B,C$
remain fixed and $D$ moves along $\bm\xi$. For each edge vector $\bm e$,
\begin{equation}\label{eq:edgegrowth}
  \bigl|\Phi^{\bm\xi}_{t}\bm e\bigr|^{2}
  =|\bm e|^{2}+(t^{2}-1)(\bm e\cdot\bm\xi)^{2}.
\end{equation}
All edges orthogonal to $\bm\xi$ retain their lengths, including
the maximal edges. Every other edge grows strictly and without bound
as $t\to\infty$. At least one such edge exists by property~(i).
Hence there is a
smallest $t_{*}>1$ at which some further edge reaches length $1$, and for
$t\in[1,t_{*}]$ the diameter of $\Phi^{\bm\xi}_{t}K$ stays equal to $1$.
Because $\sigma_{\min}(\Phi^{\bm\xi}_{t})=1$, Lemma~\ref{lem:affine} gives
\begin{equation}\label{eq:nodecrease}
  C\bigl(\Phi^{\bm\xi}_{t}K\bigr)
  \ \ge\ \sigma_{\min}\bigl(\Phi^{\bm\xi}_{t}\bigr)\,C(K)=C(K).
\end{equation}
So $K'=\Phi^{\bm\xi}_{t_{*}}K$ lies in $\mathcal T_1$, satisfies
$C(K')\ge C(K)$, and $\mathcal M(K')$ consists of the edges of
$\mathcal M(K)$ together with at least one new edge $\bm e$ with
$\bm e\cdot\bm\xi\ne0$. Such an edge does not lie in the span of
$\mathcal M(K)$, so the span of the maximal edges grows by at least one
dimension.

\emph{Step 2. Classification of the maximal edges.}
Up to relabeling, the following cases exhaust the configurations
whose maximal edge vectors do not span $\RR^3$.
\begin{enumerate}
\item[(a)] \emph{One maximal edge}, $\mathcal M(K)=\{AB\}$. Any unit
  $\bm\xi\perp\overrightarrow{AB}$ may be used. After one stretch the
  maximal edges span a plane or all of $\RR^3$, and we continue with
  case (b), (c), (d) or Step~3.
  Figure~\ref{fig:reduction-example}(a) illustrates a stretch in this case.
\item[(b)] \emph{Two maximal edges with a common vertex},
  $\mathcal M(K)=\{AB,AC\}$. Take $A$ as the origin and $\bm\xi$
  normal to the plane $ABC$. The edges $AD,BD,CD$ grow until at
  least one becomes maximal. The edge $AD$ completes a star at $A$.
  The edges $BD$ and $CD$ complete the paths $D$--$B$--$A$--$C$
  and $B$--$A$--$C$--$D$, respectively.
  Figure~\ref{fig:reduction-example}(b)--(e) illustrates both outcomes.
\item[(c)] \emph{Two maximal edges without a common vertex},
  $\mathcal M(K)=\{AB,CD\}$. Now $\bm\xi$ is a normal to the plane
  spanned by $\overrightarrow{AB}$ and $\overrightarrow{CD}$. The four
  other edges $AC$, $AD$, $BC$, $BD$ all join $AB$ to $CD$. From
  $\overrightarrow{AD}=\overrightarrow{AC}+\overrightarrow{CD}$,
  $\overrightarrow{BC}=\overrightarrow{AC}-\overrightarrow{AB}$ and
  $\overrightarrow{BD}=\overrightarrow{AC}+\overrightarrow{CD}-\overrightarrow{AB}$,
  these four edges have the same component
  $a=\overrightarrow{AC}\cdot\bm\xi$ along $\bm\xi$, and $a\ne0$ since
  otherwise the four vertices would lie in one plane. By~\eqref{eq:edgegrowth}
  all four grow, and the stretch stops when the longest of them reaches
  length $1$. That edge joins $AB$ and $CD$ into a path. For example, if
  it is $BC$, the path is $A$--$B$--$C$--$D$, as in
  Figure~\ref{fig:reduction-example}(f), (g).
\item[(d)] \emph{Three maximal edges of one face},
  $\mathcal M(K)=\{AB,BC,CA\}$. Choose $\bm\xi$ normal to the
  plane $ABC$ as in case (b). At least one of $AD$, $BD$, $CD$
  becomes maximal, say $AD$, and then the maximal edges contain the star
  $AB,AC,AD$.
\end{enumerate}
Property~(ii) covers pairs of edges. By property~(iii), three
edges that do not form a triangle span $\RR^3$. Any four or more
edges contain a spanning tree.

\emph{Step 3. The final shape.}
Cases (b)--(d) require one stretch and case (a) requires at most two.
Up to relabeling, three edges of a
tetrahedron form a triangle, a star or a path
(Figure~\ref{fig:star-path-graphs}), and a triangle lies in one face.
Hence three linearly independent maximal edges form a star or a path, and
the final tetrahedron $\widehat K$ lies in $\mathcal S\cup\mathcal P$.

Each stretch keeps the diameter equal to $1$ and does not decrease the
constant, so $C(K)\le C(\widehat K)$ with $\widehat K\in\mathcal
S\cup\mathcal P$. Taking suprema gives one inequality
in~\eqref{eq:reduction}. The reverse inequality follows from
$\mathcal S\cup\mathcal P\subset\mathcal T_1$.
\end{proof}

\subsection{Reduced families and feasible domains}\label{sec:coords}

We now parameterize the star and path families of
Proposition~\ref{prop:reduction}. In each family the three
distinguished edges have length one and the remaining edges
have length at most one.

\paragraph{The star family.}
For the three unit edges meeting at $A$, write
\begin{align}\label{star_family_angle}
  |AB|=|AC|=|AD|=1,\qquad
  \angle BAC=\alpha,\quad \angle BAD=\beta,\quad \angle CAD=\gamma .
\end{align}
Place $A$ at the origin.  For $\bm\theta=(\alpha,\beta,\gamma)$, the Gram matrix is defined by
\begin{align}\label{eq:gram}
  G(\bm\theta):=LL^{\tr}
   =\begin{pmatrix}
      1 & \cos\alpha & \cos\beta\\
      \cos\alpha & 1 & \cos\gamma\\
      \cos\beta & \cos\gamma & 1
    \end{pmatrix},
  \qquad
  L=\begin{pmatrix}
      \overrightarrow{AB}^{\tr}\\ \overrightarrow{AC}^{\tr}\\ \overrightarrow{AD}^{\tr}
    \end{pmatrix}\in\RR^{3\times3},
\end{align}
where the rows of $L$ are the transposed position vectors of $B,C,D$.
A direct computation yields
\begin{align}
 \det G(\bm\theta)&=1-\cos^{2}\alpha-\cos^{2}\beta-\cos^{2}\gamma
         +2\cos\alpha\cos\beta\cos\gamma \notag\\
 \label{eq:gram-det-expand}
       &=4\sin s\sin(s-\alpha)\sin(s-\beta)\sin(s-\gamma),
 \qquad s=\tfrac{\alpha+\beta+\gamma}{2}.
\end{align}
The remaining edges are chords of the unit sphere,
\begin{align}\label{eq:star-chords}
  |BC|=2\sin\tfrac{\alpha}{2},\qquad
  |BD|=2\sin\tfrac{\beta}{2},\qquad
  |CD|=2\sin\tfrac{\gamma}{2}.
\end{align}
Requiring them to be at most $1$ gives
\begin{align}\label{star_require1}
  0<\alpha,\beta,\gamma\le\frac{\pi}{3}.
\end{align}

Relabelling $B,C,D$ allows us to order the angles. The feasible domain is
\begin{align}\label{eq:star-angular-domain}
 \Theta_{\mathcal S}:=\{(\alpha,\beta,\gamma):
 \, 0< \alpha \le \beta \le \gamma \le \frac{\pi}{3}, \,
 \gamma < \alpha + \beta\}.
   \end{align}
Indeed, the three unit vectors are linearly independent precisely
when $G(\bm\theta)\succ0$. Its first two leading principal minors
are positive by~\eqref{star_require1}. For the ordered angles,
$\sin s$, $\sin(s-\alpha)$ and $\sin(s-\beta)$ are positive.
Thus~\eqref{eq:gram-det-expand} gives $\det G(\bm\theta)>0$
exactly when $\gamma<\alpha+\beta$.
\paragraph{The path family.}
Three unit edges form the chain $A$--$B$--$C$--$D$. Write
\begin{align*}
  |AB|=|BC|=|CD|=1,\qquad
  \angle ABC=\theta_{1},\quad \angle BCD=\theta_{2},\quad
  \varphi=\text{dihedral angle about }BC .
\end{align*}
Place $B=(0,0,0)^{\tr}$, $C=(1,0,0)^{\tr}$, and $A$ in the
$xy$-plane with
\begin{align}\label{eq:path-A}
  A=(\cos\theta_{1},\ \sin\theta_{1},\ 0)^{\tr}.
\end{align}
The $x$-component of $\overrightarrow{CD}$ is $-\cos\theta_2$,
and its projection onto the $yz$-plane has length $\sin\theta_2$.
The dihedral angle $\varphi$ determines the direction of this
projection, so
\begin{align}\label{eq:path-D}
  D=\bigl(1-\cos\theta_2,\ \sin\theta_2\cos\varphi,\
             \sin\theta_2\sin\varphi\bigr)^{\tr}.
\end{align}
Nondegeneracy and reversal of the chain allow us to take
\begin{align}\label{path_require1}
  \varphi\in(0,\pi),\qquad \theta_{1}\le\theta_{2}.
\end{align}
As in~\eqref{eq:star-chords}, the restrictions $|AC|\le1$ and
$|BD|\le1$ are equivalent to
\begin{align}\label{path_require2}
  0<\theta_{1} ,\theta_{2}\le\frac{\pi}{3}.
\end{align}
Equations~\eqref{eq:path-A} and~\eqref{eq:path-D} give
\begin{align}
\begin{split}
\label{eq:AD}
  |AD|^{2}&=\bigl(1-\cos\theta_{1}-\cos\theta_{2}\bigr)^{2}
          +\sin^{2}\theta_{1}+\sin^{2}\theta_{2}
          -2\sin\theta_{1}\sin\theta_{2}\cos\varphi\\
       &=1+2 \left[ (1-\cos \theta_1) (1-\cos \theta_2) - \sin\theta_1 \sin \theta_2 \cos\varphi\right].
          \end{split}
\end{align}
For fixed $\theta_1,\theta_2$, this expression increases strictly
with $\varphi$ on $(0,\pi)$. By~\eqref{path_require2}, the constraint
$|AD|\le1$ is equivalent to
\begin{align*}
\cos \varphi \ge \frac{ (1-\cos \theta_1) (1-\cos \theta_2) }{\sin\theta_1 \sin \theta_2}
=\tan \frac{\theta_1}{2} \tan \frac{\theta_2}{2}.
\end{align*}
Thus,
\begin{align}\label{phi_max}
\varphi \le \varphi_{\max}(\theta_1, \theta_2):= \arccos \left( \tan \frac{\theta_1}{2} \tan \frac{\theta_2}{2}\right).
\end{align}
The feasible domain for the path family is therefore
 \begin{align}\label{eq:exp-path-domain}
 \Theta_{\mathcal P}
 =\{(\theta_1,\theta_2,\varphi):0<\theta_1 \le \theta_2\le\pi/3,
                 \ 0<\varphi\le\varphi_{\max}(\theta_1,\theta_2)\}.
\end{align}

\section{A unified Gram-matrix perturbation framework}
\label{sec:three-parameter}

The affine comparison of Lemma~\ref{lem:affine} applies to both reduced
families in Proposition~\ref{prop:reduction}. We first express this
comparison in terms of three independent edge vectors, and then give a
common box-covering theorem in Gram coordinates. The star and path
families have different geometric feasible sets, but use the same
matrix comparison. These estimates require neither a simple first
eigenvalue nor differentiability with respect to parameters.

\subsection{Affine comparison in Gram coordinates}
\label{subsec:perturb-domain}

For the two reduced families, use the directed edge vectors
\[
 (\bm e_1,\bm e_2,\bm e_3)=
 \begin{cases}
 (\overrightarrow{AB},\overrightarrow{AC},\overrightarrow{AD}),
       &\text{star family},\\
 (\overrightarrow{AB},\overrightarrow{BC},\overrightarrow{CD}),
       &\text{path family}.
 \end{cases}
\]
The three vectors have unit length on the reduced families and are
linearly independent by Section~\ref{sec:reduction}. Retaining the row
convention of~\eqref{eq:gram}, set
\begin{equation}\label{eq:perturb-gram}
 L_K=\begin{pmatrix}\bm e_1^{\tr}\\\bm e_2^{\tr}\\\bm e_3^{\tr}\end{pmatrix},
 \qquad G_K=L_KL_K^{\tr}.
\end{equation}
With $A$ at the origin, the other vertices are $\bm e_1,\bm e_2,\bm e_3$
for the star, and $\bm e_1,\bm e_1+\bm e_2,
\bm e_1+\bm e_2+\bm e_3$ for the path. Thus a linear map matching
the three corresponding edge vectors matches all four labeled
vertices. The same edge conventions may be used on any labeled
nondegenerate reference tetrahedron, whose distinguished edges need
not have unit length.

For a symmetric matrix $H$ and a positive definite matrix $G_0$, define
\begin{equation}\label{eq:perturb-generalized}
 \lambda_{\max}(H,G_0)=\max_{\bm z\ne0}
  \frac{\bm z^{\tr}H\bm z}{\bm z^{\tr}G_0\bm z},
 \qquad
 \lambda_{\min}(H,G_0)=\min_{\bm z\ne0}
  \frac{\bm z^{\tr}H\bm z}{\bm z^{\tr}G_0\bm z}.
\end{equation}
For any real $q$, $H\preceq qG_0$ if and only if
$\lambda_{\max}(H,G_0)\le q$.

\begin{theorem}\label{thm:perturb-gram}
Let $K_0$ and $K$ be nondegenerate tetrahedra with corresponding
vertex labels and the same choice of edge convention as above.
Then
\begin{equation}\label{eq:perturb-two-sided}
 \sqrt{\lambda_{\min}(G_K,G_{K_0})}\,C(K_0)
 \le C(K)\le
 \sqrt{\lambda_{\max}(G_K,G_{K_0})}\,C(K_0).
\end{equation}
\end{theorem}

\begin{proof}
Let $\bm e_i^0$ denote the corresponding edge vectors of $K_0$.
After translating the vertex $A$ of each tetrahedron to the origin,
the linear part of the affine map from $K_0$ to $K$ satisfies
$W_{K_0\to K}\bm e_i^0=\bm e_i$, $i=1,2,3$, and is given by
\begin{equation}\label{eq:perturb-affine-map}
 W_{K_0\to K}=L_K^{\tr}L_{K_0}^{-\tr}.
\end{equation}
For $\bm x=L_{K_0}^{\tr}\bm z$ we have
\begin{equation*}
 \frac{|W_{K_0\to K}\bm x|^2}{|\bm x|^2}
 =\frac{ \left( \bm x^{\tr} L_{K_0}^{-1}  \right) L_{K} L_K^\tr \left( L_{K_0}^{-\tr} \bm x\right)}{ \bm x^\tr \bm x}
 =\frac{\bm z^{\tr}G_K\bm z}{\bm z^{\tr}G_{K_0}\bm z}.
\end{equation*}
As $L_{K_0}$ is invertible, the extrema of this quotient are the squares
of the extreme singular values of $W_{K_0\to K}$.
Lemma~\ref{lem:affine} then gives~\eqref{eq:perturb-two-sided}.
\end{proof}

\subsection{A unified box-covering theorem}
\label{subsec:perturb-box}

For tetrahedra in the two reduced families, the diagonal entries of
$G_K$ are one. We introduce the common Gram coordinates
$\bm r=(r_{12},r_{13},r_{23})$ and define
\begin{equation}\label{eq:unified-gram}
 \mathcal G(\bm r)=
 \begin{pmatrix}1&r_{12}&r_{13}\\r_{12}&1&r_{23}\\r_{13}&r_{23}&1\end{pmatrix}.
\end{equation}
Each off-diagonal entry is linear in its corresponding Gram coordinate, so $\mathcal G(\bm r)$ is affine in $\bm r$.
Let $\mathcal F\in\{\mathcal S,\mathcal P\}$, and denote by
$\mathcal D_{\mathcal F}^{r}$ the feasible domain in the common Gram
coordinates for the corresponding edge convention. For
$\bm r\in\mathcal D_{\mathcal F}^{r}$, write $K_{\mathcal F}(\bm r)$ for
the associated tetrahedron, which is determined up to rigid motions
(including reflections). The feasible domains and their relation to
the angular parameters will be specified below.
Consider a box
\[
 Q=\prod_{\nu\in\{12,13,23\}}[r_{\nu,-},r_{\nu,+}],
\]
and denote its corner set by $\mathcal V(Q)$.

\begin{lemma}\label{lem:gram-box-convex}
For every $\bm r\in Q$ there exist weights
$\omega_{\bm v}(\bm r)\ge0$ such that
\begin{equation}\label{eq:gram-box-convex}
 \mathcal G(\bm r)=\sum_{\bm v\in\mathcal V(Q)}
 \omega_{\bm v}(\bm r)\mathcal G(\bm v),
 \qquad
 \sum_{\bm v\in\mathcal V(Q)}\omega_{\bm v}(\bm r)=1.
\end{equation}
\end{lemma}

\begin{proof}
For each $\nu\in\{12,13,23\}$ with $r_{\nu,-}<r_{\nu,+}$, set
\[
 t_\nu=\frac{r_\nu-r_{\nu,-}}{r_{\nu,+}-r_{\nu,-}},
 \qquad w_{\nu,0}=1-t_\nu,\quad w_{\nu,1}=t_\nu.
\]
If the endpoints coincide, set $t_\nu=0$ and use the same weights.
Write $r_{\nu,0}=r_{\nu,-}$ and $r_{\nu,1}=r_{\nu,+}$. Then
$r_\nu=w_{\nu,0}r_{\nu,0}+w_{\nu,1}r_{\nu,1}$.
For $i,j,k\in\{0,1\}$, let
\[
 \bm v_{ijk}=(r_{12,i},r_{13,j},r_{23,k}),\qquad
 \omega_{ijk}=w_{12,i}w_{13,j}w_{23,k}.
\]
These weights are nonnegative, sum to one and satisfy
$\bm r=\sum_{i,j,k=0}^1\omega_{ijk}\bm v_{ijk}$.
Combining weights at coincident corners and using the affine
dependence of $\mathcal G$ on $\bm r$ gives~\eqref{eq:gram-box-convex}.
\end{proof}

\begin{theorem}\label{thm:perturb-box}
Let $Q\cap\mathcal D_{\mathcal F}^{r}\ne\varnothing$ and fix a
nondegenerate reference tetrahedron $K_0$ with Gram matrix $G_0=G_{K_0}$.
Define
\begin{equation}\label{eq:gram-box-factor}
 q_Q=\max_{\bm v\in\mathcal V(Q)}
 \lambda_{\max}(\mathcal G(\bm v),G_0),
 \qquad U_Q=\sqrt{q_Q}.
\end{equation}
Then
\begin{equation}\label{eq:gram-box-bound}
 \sup_{\bm r\in Q\cap\mathcal D_{\mathcal F}^{r}}
 C(K_{\mathcal F}(\bm r))\le U_Q C(K_0).
\end{equation}
\end{theorem}

\begin{proof}
By definition of $q_Q$,
$\mathcal G(\bm v)\preceq q_QG_0$ for every corner
$\bm v\in\mathcal V(Q)$. Using~\eqref{eq:gram-box-convex}, we obtain
\begin{align*}
 \mathcal G(\bm r)
 =\sum_{\bm v\in\mathcal V(Q)}\omega_{\bm v}(\bm r)\mathcal G(\bm v)
 \preceq
 \sum_{\bm v\in\mathcal V(Q)}\omega_{\bm v}(\bm r)q_QG_0
 =q_QG_0 .
\end{align*}
Since $Q$ contains a feasible point with positive definite Gram matrix,
we have $q_Q>0$. For every $\bm r\in Q\cap\mathcal D_{\mathcal F}^{r}$,
Theorem~\ref{thm:perturb-gram} yields
$C(K_{\mathcal F}(\bm r))\le\sqrt{q_Q}C(K_0)$.
Taking the supremum gives~\eqref{eq:gram-box-bound}.
\end{proof}

\begin{remark}
The corner matrices enter only through the affine comparison.
The corners may lie outside the feasible domain. The reference
tetrahedron may also lie outside the box and need not have unit
diameter, provided $G_0\succ0$ and the edge convention is unchanged.
 \end{remark}

For a certified reference bound $C(K_0)\le U_0$ and a prescribed
target $t>0$, set $q=(t/U_0)^2$. The condition
\begin{equation}\label{eq:gram-box-test}
 qG_0-\mathcal G(\bm v)\succeq0,
 \qquad \bm v\in\mathcal V(Q),
\end{equation}
is sufficient to prove $C(K_{\mathcal F}(\bm r))\le t$ on the
feasible part of $Q$. This is the corner test used in the numerical
covering procedure.

\subsection{Application to the star and path families}
\label{subsec:perturb-star}

We now construct the Gram-coordinate boxes needed to apply
Theorem~\ref{thm:perturb-box} to the two angular parameter domains
of Section~\ref{sec:coords}.
To simplify the construction, we allow all permutations of the
star angles and both orientations of the path. The ordered domains
$\Theta_{\mathcal S}$ and $\Theta_{\mathcal P}$ in
\eqref{eq:star-angular-domain} and~\eqref{eq:exp-path-domain}
remain convenient for stating the bounds.

\paragraph{The star family.}
For $\bm\theta=(\alpha,\beta,\gamma)$, set
\[
 \bm r_{\mathcal S}(\bm\theta)=(\cos\alpha,\cos\beta,\cos\gamma),
 \qquad G(\bm\theta)=\mathcal G(\bm r_{\mathcal S}(\bm\theta)).
\]
The full feasible domain is
\[
 \mathcal D_{\mathcal S}^r
 =\{\bm r\in[1/2,1)^3:\mathcal G(\bm r)\succ0\}.
\]
Consider an angular box
$Q_{\mathcal S}=[\alpha_0,\alpha_1]\times[\beta_0,\beta_1]
\times[\gamma_0,\gamma_1]\subset[0,\pi/3]^3$.
As cosine is decreasing on this interval, its image in the common
Gram coordinates is exactly the box
\begin{equation}\label{eq:star-gram-box}
 \begin{split}
 Q_{\mathcal S}^r={}&[\cos\alpha_1,\cos\alpha_0]
 \times[\cos\beta_1,\cos\beta_0] \times[\cos\gamma_1,\cos\gamma_0].
 \end{split}
\end{equation}
The corners of $Q_{\mathcal S}^r$ are the images of the angular
corners. Write $K_{\bm\theta}=K_{\mathcal S}(\bm r_{\mathcal S}(\bm\theta))$.
Applying~\eqref{eq:gram-box-bound} to $Q_{\mathcal S}^r$ gives
\[
 \sup_{\bm\theta\in Q_{\mathcal S}\cap\Theta_{\mathcal S}}
 C(K_{\bm\theta})\le\sqrt{q_{\mathcal S}}C(K_0),
 \qquad
 q_{\mathcal S}=\max_{\bm v\in\mathcal V(Q_{\mathcal S})}
 \lambda_{\max}(\mathcal G(\bm r_{\mathcal S}(\bm v)),G_0),
\]
whenever the intersection is nonempty. The same estimate holds on
the full feasible angular domain, without imposing the ordering of
the angles.

\paragraph{The path family.}
Let $\bm\eta=(\theta_1,\theta_2,\varphi)$ be as in
\eqref{eq:exp-path-domain} and  set
\begin{equation}\label{eq:path-gram-coordinates}
 x=\cos\theta_1,\qquad y=\cos\theta_2,\qquad
 z=xy-\sqrt{1-x^2}\sqrt{1-y^2}\cos\varphi .
\end{equation}
The three pairwise inner products are
$\bm e_1\cdot\bm e_2=-x$, $\bm e_2\cdot\bm e_3=-y$ and
$\bm e_1\cdot\bm e_3=z$.
Thus the common Gram coordinates are
$\bm r_{\mathcal P}(\bm\eta)=(-x,z,-y)$. Write
$K_{\bm\eta}=K_{\mathcal P}(\bm r_{\mathcal P}(\bm\eta))$.
In terms of the variables $(x,y,z)$, the Gram matrix is
\begin{equation}\label{eq:path-gram}
 \mathcal G_{\mathcal P}(x,y,z)=\mathcal G(\bm r_{\mathcal P}(\bm\eta))=
 \begin{pmatrix}
 1&-x&z\\
 -x&1&-y\\
 z&-y&1
 \end{pmatrix}.
\end{equation}
Each entry is affine in $(x,y,z)$, as required by
\eqref{eq:unified-gram}.
A direct computation gives
\begin{equation}\label{eq:path-gram-det}
 \det\mathcal G_{\mathcal P}(x,y,z)
 =(1-x^2)(1-y^2)-(z-xy)^2
 =\sin^2\theta_1\sin^2\theta_2\sin^2\varphi,
\end{equation}
where the last equality holds for coordinates obtained from
\eqref{eq:path-gram-coordinates}. The remaining squared edge lengths are
\begin{equation}\label{eq:path-gram-edges}
 |AC|^2=2-2x,\qquad |BD|^2=2-2y,\qquad |AD|^2=3-2x-2y+2z.
\end{equation}
Consequently the full feasible domain in $(x,y,z)$ is
\begin{equation}\label{eq:path-gram-domain}
 \mathcal D_{\mathcal P}^{xyz}
 =\{(x,y,z):1/2\le x,y<1,\ z\le x+y-1,\ \mathcal G_{\mathcal P}(x,y,z)\succ0\}.
\end{equation}
The map $(x,y,z)\mapsto(-x,z,-y)$ takes
$\mathcal D_{\mathcal P}^{xyz}$ onto $\mathcal D_{\mathcal P}^r$
and maps boxes to boxes.
Unlike the star mapping, the coordinate map~\eqref{eq:path-gram-coordinates}
couples the three angles, so the image of an angular box is generally
not a box. Nevertheless, it admits a rigorous enclosing Gram box.
Consider
\[
 Q_{\mathcal P}=[a_1,b_1]\times[a_2,b_2]\times[a_\varphi,b_\varphi],
 \qquad
 0\le a_i\le b_i\le\pi/3,\quad
 0\le a_\varphi\le b_\varphi\le\pi/2 .
\]
This range contains the full feasible domain by the bound on
$\varphi$ in~\eqref{phi_max}. Put
\[
 x_-=\cos b_1,\quad x_+=\cos a_1,\qquad
 y_-=\cos b_2,\quad y_+=\cos a_2 .
\]
On the stated angular range, $z$ is nonincreasing in $\theta_1$ and
$\theta_2$ and nondecreasing in $\varphi$. Indeed,
\[
 \frac{\partial z}{\partial\theta_1}
 =-\sin\theta_1\cos\theta_2
  -\cos\theta_1\sin\theta_2\cos\varphi\le0,
 \qquad
 \frac{\partial z}{\partial\varphi}
 =\sin\theta_1\sin\theta_2\sin\varphi\ge0.
\]
The derivative with respect to $\theta_2$ is treated similarly. On the
feasible part of the box,~\eqref{eq:path-gram-domain} also gives
$z\le x+y-1\le x_++y_+-1$. Thus we may take
\begin{equation}\label{eq:path-angle-enclosure}
 \begin{aligned}
 z_-&=x_-y_--\sin b_1\sin b_2\cos a_\varphi,\\
 z_+&=\min\{x_+y_+-\sin a_1\sin a_2\cos b_\varphi,
                         \ x_++y_+-1\}.
 \end{aligned}
\end{equation}
If $z_->z_+$, the feasible part is empty. Otherwise the Gram coordinates
of every feasible point belong to
\[
 Q_{\mathcal P}^{xyz}=[x_-,x_+]\times[y_-,y_+]\times[z_-,z_+].
\]
We apply Theorem~\ref{thm:perturb-box} after the signed permutation
above. If $Q_{\mathcal P}\cap\Theta_{\mathcal P}\ne\varnothing$, then
\[
 \sup_{\bm\eta\in Q_{\mathcal P}\cap\Theta_{\mathcal P}}
 C(K_{\bm\eta})\le\sqrt{q_{\mathcal P}}C(K_0),
 \qquad
 q_{\mathcal P}=\max_{\bm v\in\mathcal V(Q_{\mathcal P}^{xyz})}
 \lambda_{\max}(\mathcal G_{\mathcal P}(\bm v),G_0).
\]

\subsection{Perturbation along the equal-angle star family}
\label{subsec:perturb-diagonal}

The tetrahedra in~\eqref{eq:Teps} have three equal angles at the apex.
We now vary their common angle $\varepsilon$ at unit diameter.
For $0<\varepsilon\le\pi/3$, let
$K_\varepsilon:=K_{(\varepsilon,\varepsilon,\varepsilon)}$ and set
\[
 G_\varepsilon=(1-\cos\varepsilon)I
 +\cos\varepsilon\,\bm e\bm e^{\tr},
 \qquad \bm e=(1,1,1)^{\tr}.
\]
The eigenvalues of $G_\varepsilon$ on $\operatorname{span}\{\bm e\}$ and $\bm e^\perp$
are $1+2\cos\varepsilon$ and $1-\cos\varepsilon$, respectively.
The latter has multiplicity two. For a fixed reference angle
$0<\varepsilon_0\le\pi/3$, Theorem~\ref{thm:perturb-gram} gives
\begin{equation}\label{eq:perturb-diagonal-point}
 C(K_\varepsilon)\le
 \max\left\{
 \sqrt{\frac{1+2\cos\varepsilon}{1+2\cos\varepsilon_0}},
 \sqrt{\frac{1-\cos\varepsilon}{1-\cos\varepsilon_0}}
 \right\}C(K_{\varepsilon_0}).
\end{equation}
If $\varepsilon\in[a,b]\subset(0,\pi/3]$ and
$\varepsilon_0\in[a,b]$, the first ratio decreases with respect to
$\varepsilon$ and the second increases. Thus
\begin{equation}\label{eq:perturb-diagonal-interval}
 \sup_{\varepsilon\in[a,b]}C(K_\varepsilon)
 \le U_{\mathrm{diag}}([a,b];\varepsilon_0)C(K_{\varepsilon_0}),
\end{equation}
where
\begin{equation}\label{eq:perturb-diagonal-factor}
 U_{\mathrm{diag}}([a,b];\varepsilon_0)
 =\max\left\{
 \sqrt{\frac{1+2\cos a}{1+2\cos\varepsilon_0}},
 \sqrt{\frac{1-\cos b}{1-\cos\varepsilon_0}}
 \right\}.
\end{equation}
In particular, taking the right endpoint $\varepsilon_0=b$ gives
\begin{equation}\label{eq:perturb-diagonal-right}
 \sup_{\varepsilon\in[a,b]}C(K_\varepsilon)
 \le\sqrt{\frac{1+2\cos a}{1+2\cos b}}\,C(K_b).
\end{equation}
These formulas hold for $0<a\le b\le\pi/3$ and, by taking the
supremum over positive $\varepsilon$, extend to $a=0<b$ without
defining a constant on the degenerate shape at $\varepsilon=0$.
No monotonicity of $C(K_\varepsilon)$ is required in this argument.

\section{Interval-arithmetic enclosures over the reduced families}
\label{sec:results}

The analytic reduction leaves two continuous three-parameter problems.
For unit-diameter tetrahedra, write
\begin{equation*}
 S^*:=\sup_{K\in\mathcal S}C(K),\qquad
 P^*:=\sup_{K\in\mathcal P}C(K),\qquad
 \kappa=\max\{S^*,P^*\}.
\end{equation*}

\subsection{From a single tetrahedron to a family of shapes}

For a fixed $K$, a nonzero polynomial in $\PP_M(K)\cap V_F(K)$
gives a lower bound $L_M(K)$ for $C(K)$ via~\eqref{CK_value}.
We use generalized Koornwinder polynomials with parameters
$(-1,-1,-1,-1)$~\cite{JiaLiZhang2022,Koornwinder1975}.
We impose the face constraints exactly and evaluate the norm ratio
using exact polynomial moments and interval bounds for the geometry.

For an upper bound, subdivide $K$ into tetrahedra with $n$
subdivisions per edge. The CR interpolant on the submesh preserves
the four original face integrals by summation over the subfaces.
Integration by parts on each subcell shows that it is the orthogonal
projection in the broken energy inner product. Applying
\eqref{eq:projection-bound} to the first constrained eigenvalue
in~\eqref{eq:C-lambda} with the subcell estimate
of~\cite[Thm.~3.4]{Liu2015} gives
\begin{equation}\label{eq:main-pointwise-bounds}
 U_n(K)=\operatorname{up}\sqrt{
   (\underline\lambda_{1,n}^{\mathrm{CR}})^{-1}
   +(0.3804 \overline{h})^2},
 \qquad L_M(K)\le C(K)\le U_n(K).
\end{equation}
Here $\underline\lambda_{1,n}^{\mathrm{CR}}$ is a certified lower
bound for the first constrained CR eigenvalue on the submesh,
$\overline h$ bounds the largest subcell diameter from above, and
$\operatorname{up}$ denotes upward rounding.
Theorem~\ref{thm:perturb-box} extends an upper bound at a reference
tetrahedron to every feasible shape in a box. For the full covers
below, we use $C(T)\le\kappa h_T$ on each subcell $T$ in place
of the preliminary estimate $C(T)\le0.3804h_T$.

\paragraph{Computational supplement.}
The accompanying supplement, \emph{Computational details for the CR
and ECR interpolation constants on tetrahedra}, describes the
discretizations, calibration tests and covering procedures. A separate
program checks the stored eigenvalue bounds, corner comparisons and
exclusions for both families.
\subsection{Results}

We bisect boxes in Gram coordinates and use vertex relabeling to
restrict the search to one ordering. On each certified box, a
reference tetrahedron $K_j$ has a Gram matrix $G_j$ that dominates
the corner matrices in the positive semidefinite order. We then
use~\eqref{eq:gram-box-test} with $q=1$. If the geometric constraints
leave only one feasible corner, we test just that corner. All
remaining boxes are excluded by geometry or symmetry.

For each reference $K_j$ assigned to family $\mathcal F$, let
$\underline\lambda_j^{\mathrm{CR}}$ be a certified lower bound for
the first constrained CR eigenvalue on its submesh, and let $h_j$
bound the largest subcell diameter from above. The certificates give
\[
 (\underline\lambda_j^{\mathrm{CR}})^{-1}+B^2 h_j^2\le t_{\mathcal F}^2,
 \qquad h_j<1,\qquad
 B=t_{\mathcal S}=0.1598,\quad t_{\mathcal P}=0.155 .
\]
The subcell estimate $C(T)\le\kappa h_T$ and the projection bound give
$C(K)^2\le(\underline\lambda_j^{\mathrm{CR}})^{-1}+\kappa^2h_j^2$ for every $K$ in a box
certified by $K_j$. If $\kappa>B$, the complete covers and
\eqref{eq:reduction} would imply
\[
 \kappa^2\le B^2+(\kappa^2-B^2)\max_j h_j^2<\kappa^2 .
\]
Hence $\kappa\le B$. Substitution into the reference bounds gives
$C(K)\le t_{\mathcal F}$ throughout each family.
Table~\ref{tab:family-summary} summarizes the two covers.

\begin{table}[pos=!htbp]
\centering\small
\caption{Bounds for the CR suprema and counts of reference shapes and
terminal boxes. The star lower bound follows from~\eqref{eq:Teps}
and Theorem~\ref{thm:lower}. The path lower bound comes from
the tetrahedron in Figure~\ref{fig:path-witness-shape}.}
\label{tab:family-summary}
\begin{tabular}{lcccccc}
\toprule
Family & Lower bound & Upper bound & References & Certified
 & \shortstack{Excluded by\\geometry} & \shortstack{Excluded by\\symmetry}\\
\midrule
Star, $S^*$ & $1/(2\pi)\approx0.159155$ & $0.1598$ & 165 & 232 & 13 & 86\\
Path, $P^*$ & $0.148934768$ & $0.155$ & 179 & 203 & 92 & 30\\
\bottomrule
\end{tabular}
\end{table}

\begin{theorem}[computer-assisted]\label{thm:main-enclosure}
For unit-diameter tetrahedra, $C(K)\le0.1598$ on $\mathcal S$ and
$C(K)\le0.155$ on $\mathcal P$. Consequently,
\begin{equation}\label{eq:main-family-separation}
 P^*\le0.155<\frac1{2\pi}\le S^*\le0.1598,
\end{equation}
so that $\kappa=S^*$ and
\begin{equation}\label{eq:main-global-enclosure}
 \frac1{2\pi}\le\kappa\le0.1598 .
\end{equation}
\end{theorem}

The upper endpoint in~\eqref{eq:main-global-enclosure} exceeds
the lower endpoint by less than $0.41\%$.

\paragraph{The star family.}
The largest sampled lower bounds occur when all three star angles
are small. At $\varepsilon=0.1^\circ$, the equal-angle star gives
$C(K_\varepsilon)\ge0.159154882490$, within $6.1\times10^{-8}$ of
$1/(2\pi)$. For angles tending to zero at arbitrary relative rates,
we obtain
\begin{equation}\label{eq:main-small-angle}
 C_*^0:=\lim_{\delta\rightarrow0^+}
 \sup_{\bm\theta\in\Theta_{\mathcal S}\cap[0,\delta]^3}
 C(K_{\bm\theta}),\qquad
 \frac1{2\pi}\le C_*^0\le0.159774.
\end{equation}
Indeed, $G(\bm\theta)$ tends uniformly to $\bm e\bm e^{\tr}$
on these shrinking boxes, where $\bm e=(1,1,1)^{\tr}$.
For the equal-angle reference with $\varepsilon_0=2.5^\circ$,
we have $C(K_{\varepsilon_0})\le0.159722686$.
Taking the limit in~\eqref{eq:perturb-two-sided} and using the
eigenvalues of $G_{\varepsilon_0}$ from
Section~\ref{subsec:perturb-diagonal} gives
$C_*^0\le0.159722686\sqrt{3/(1+2\cos\varepsilon_0)}\le0.159774$.
The lower bound follows from the sequence in~\eqref{eq:Teps}.

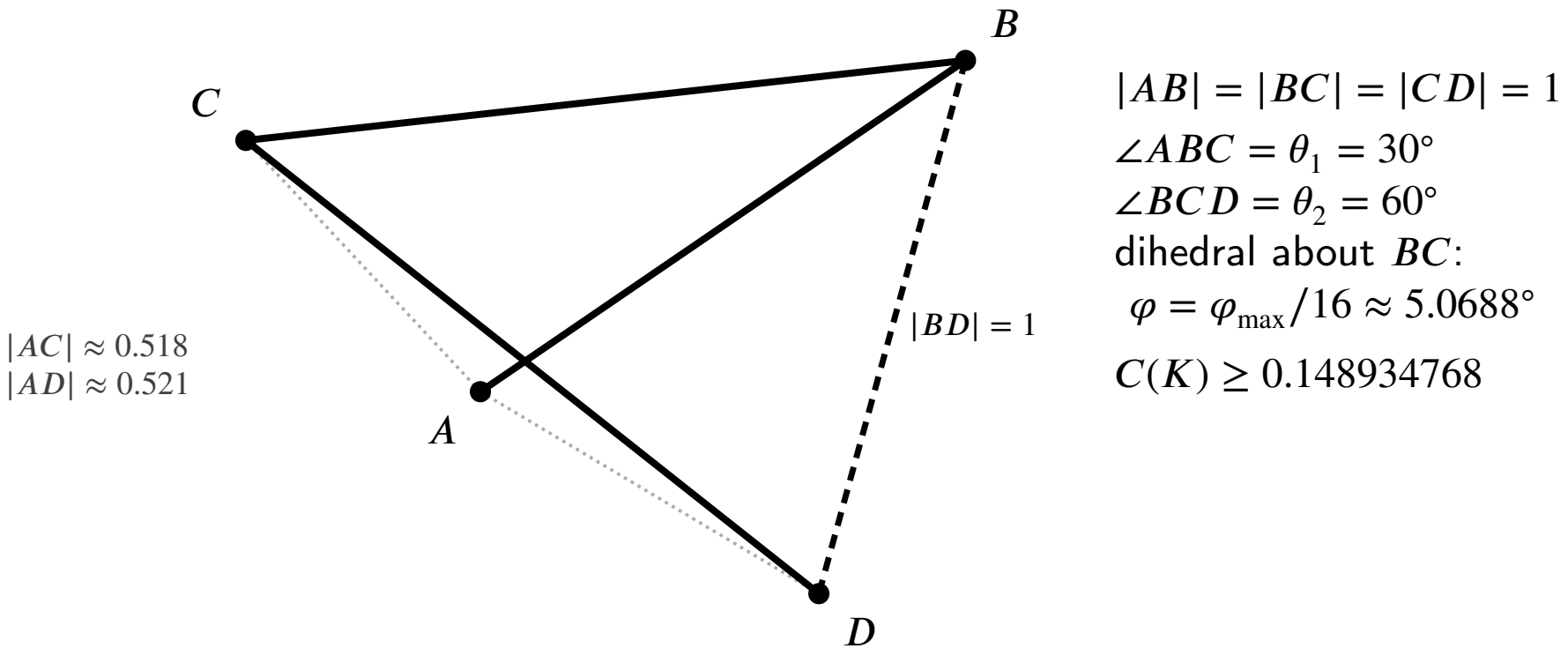
\begin{figure}[pos=!htbp]
\centering
\begin{tikzpicture}[
  >=Latex,
  vertex/.style={circle,fill=black,inner sep=1.6pt},
  maxedge/.style={line width=1.5pt},
  bdedge/.style={line width=1.3pt,densely dashed},
  otheredge/.style={gray!65,densely dotted,line width=.7pt},
  lbl/.style={font=\small}
]
\coordinate (A) at (-1.040,-0.585);
\coordinate (B) at (2.6, 1.9);
\coordinate (C) at (-2.8, 1.3);
\coordinate (D) at (1.5,-2.1);

\draw[otheredge] (A) -- (C);
\draw[otheredge] (A) -- (D);
\node[gray!50!black,font=\scriptsize,align=left,anchor=east] at (-3.1,-0.4)
  {$|AC|\approx0.518$\\ $|AD|\approx0.521$};
\draw[bdedge]    (B) -- (D) node[midway,right=2pt,font=\scriptsize,
  fill=white,inner sep=1pt] {$|BD|=1$};
\draw[maxedge]   (A) -- (B);
\draw[maxedge]   (B) -- (C);
\draw[maxedge]   (C) -- (D);

\node[vertex,label={below left:$A$}] at (A) {};
\node[vertex,label={above right:$B$}] at (B) {};
\node[vertex,label={above left:$C$}] at (C) {};
\node[vertex,label={below right:$D$}] at (D) {};

\node[lbl,align=left] at (5.4,0.6)
  {$|AB|=|BC|=|CD|=1$\\[2pt]
   $\angle ABC=\theta_1=30^\circ$\\
   $\angle BCD=\theta_2=60^\circ$\\
   dihedral about $BC$:\\ $\ \varphi=\varphi_{\max}/16\approx5.0688^\circ$\\[4pt]
   $C(K)\ge0.148934768$};
\end{tikzpicture}
\caption{The tetrahedron $K_{\bm\eta}$ with the largest certified
lower bound among the paths tested. The three thick edges form the
unit path, and the dashed edge $BD$ also has length one. The sketch
is schematic. Whether this tetrahedron maximizes $C(K)$ over
$\mathcal P$ is unknown.}
\label{fig:path-witness-shape}
\end{figure}

\paragraph{The path family.}
The largest certified lower bound in our path search is
$C(K_{\bm\eta})\ge0.148934768$ at
\[
 \bm\eta=(30^\circ,60^\circ,\varphi_{\max}(30^\circ,60^\circ)/16).
\]
Here $\theta_2=60^\circ$ makes $BD$ a fourth unit edge
(Figure~\ref{fig:path-witness-shape}). Any certified upper bound
for $P^*$ below $1/(2\pi)$ suffices to separate the two families
in~\eqref{eq:main-family-separation}.

\subsection{Extension to the enriched Crouzeix--Raviart element}
\label{sec:ecr-extension}

On $K$, the ECR interpolant takes values in
$\PP_1(K)\oplus\operatorname{span}\{|\bm x|^2\}$ and preserves
the four face averages and the cell average~\cite{HuMa2015,XieXieLiu2018}.
Its error space is
\[
 V_{\mathrm{ECR}}(K)
 :=\left\{v\in V_F(K):\int_K v\,dx=0\right\}.
\]
As in~\eqref{CK_value}, the optimal local constant is
\[
 C_{\mathrm{ECR}}(K)
 =\sup_{v\in V_{\mathrm{ECR}}(K)\setminus\{0\}}
    \frac{\|v\|_{0,K}}{|v|_{1,K}}.
\]
Affine maps preserve the additional cell constraint. Thus the
affine comparison and shape reduction apply to $C_{\mathrm{ECR}}(K)$.
With
\[
 S_{\mathrm{ECR}}^*:=\sup_{K\in\mathcal S}C_{\mathrm{ECR}}(K),
 \qquad
 P_{\mathrm{ECR}}^*:=\sup_{K\in\mathcal P}C_{\mathrm{ECR}}(K),
\]
we have $\kappa_{\mathrm{ECR}}=\max\{S_{\mathrm{ECR}}^*,P_{\mathrm{ECR}}^*\}$.
\begin{theorem}[computer-assisted]\label{thm:ecr-enclosure}
The ECR constants satisfy
\[
 \begin{aligned}
 0.143057208 &\le S^*_{\mathrm{ECR}}\le 0.148450841,\\
 0.143057208 &\le P^*_{\mathrm{ECR}}\le 0.148450342.
 \end{aligned}
\]
Consequently, $0.143057208\le\kappa_{\mathrm{ECR}}\le0.148450841$.
\end{theorem}

\begin{proof}
For $0<\varepsilon\le1/2$, consider the tetrahedron with vertices
\[
 A=(0,0,0)^{\tr},\qquad B=(1,0,0)^{\tr},\qquad
 C_{\pm}=\left(\tfrac12,\sqrt{\tfrac34-\varepsilon^2},
                  \pm\varepsilon\right)^{\tr}.
\]
Each such tetrahedron belongs to both families. As $\varepsilon\to0^+$,
the norm ratio of the certified trial polynomial gives the common
lower bound $0.143057208$. Experiment~5 in the computational supplement
describes the calculation.

For the upper bounds, we solve a constrained ECR eigenproblem on a
submesh of each reference tetrahedron $K_j$. On each subcell, ECR
functions have constant normal derivatives on the faces and a
constant Laplacian. Integration by parts and the vanishing face and
cell moments of the error therefore give energy orthogonality.
Let $\underline\lambda_j^{\mathrm{ECR}}$ bound the first discrete
ECR eigenvalue from below and let $h_j$ bound the largest subcell
diameter from above. By~\eqref{eq:projection-bound},
\[
 C_{\mathrm{ECR}}(K_j)^2
 \le (\underline\lambda_j^{\mathrm{ECR}})^{-1}
       +\kappa_{\mathrm{ECR}}^2 h_j^2.
\]
The corner comparisons transfer these estimates to the covered
boxes. Since $V_{\mathrm{ECR}}(K)\subset V_F(K)$, we have
$\kappa_{\mathrm{ECR}}\le\kappa<\infty$. The covers are complete
and $h_j<1$ for all $j$, so
\[
 \kappa_{\mathrm{ECR}}^2\le
 \max_j\frac{(\underline\lambda_j^{\mathrm{ECR}})^{-1}}{1-h_j^2}.
\]
Substitution into the reference estimates and upward rounding give
the two upper endpoints.
\end{proof}

\paragraph{Arithmetic and replay.}
The accompanying Julia programs use VFEM.jl~\cite{VFEM} for
tetrahedral face connectivity and IntervalArithmetic.jl for
enclosing the reference geometry and finite element matrices.
The constrained CR and ECR eigenvalue thresholds are verified
with Veigs.jl~\cite{Veigs}, with a shifted sparse Cholesky residual
check used when needed. The cover replay verifies the reference
thresholds, the corner Gram-matrix comparisons, and the exclusion
tests on the recorded subdivision trees.  For the
Koornwinder lower bounds, the replay checks the face moments
and, for ECR, the cell moment, and encloses the Rayleigh quotient
of the stored admissible polynomial. This verification is
independent of the floating-point Ritz solve. The computation code and report on the details of the computation are available at \url{https://github.com/xfliu/crouzeix-raviart-interpolation-constant-3d}.

\section{Concluding remarks}\label{sec:conclusion}

For a tetrahedral mesh of maximum diameter $h$, the bounds proved
here give $C_h\le0.1598\,h$ for CR and $C_h\le0.148450841\,h$ for
ECR in~\eqref{eq:projection-bound}. The CR coefficient
is less than half the previous analytic estimate
of~\cite{CarstensenPuttkammer2023}. The ECR upper bound is strictly
below the analytic lower bound $1/(2\pi)$ for $\kappa$.

For CR, the affine reduction and the certified bounds at 344 reference
tetrahedra show that the star family determines the supremum.
Whether $\kappa=1/(2\pi)$ remains open. The trial function on the
collapsing tetrahedra in~\eqref{eq:Teps} gives the conjectured lower
bound. It does not establish convergence of the constrained
three-dimensional eigenproblem to the one-dimensional problem.
Even a sharp bound along this symmetric sequence would leave the
other star shapes to be controlled.

Table~\ref{tab:2d_3d} compares the optimal coefficients in two and
three dimensions. The ECR intervals are close but disjoint.
In the table, the superscript $(d)$ indicates the dimension, with
$\kappa^{(3)}=\kappa$ and $\kappa_{\mathrm{ECR}}^{(3)}=\kappa_{\mathrm{ECR}}$.

\begin{table}[pos=!htbp]
    \centering
    \caption{Bounds for the optimal CR and ECR coefficients in two and
    three dimensions.}
    \begin{tabular}{lcc}
    \toprule
    Element & Triangles & Tetrahedra \\
    \midrule
    CR & $0.1890\le\kappa^{(2)}\le0.1893$
       & $1/(2\pi)\le\kappa^{(3)}\le0.1598$ \\
    ECR & $0.14895\le\kappa_{\mathrm{ECR}}^{(2)}\le0.14899$
        & $0.143057208\le\kappa_{\mathrm{ECR}}^{(3)}\le0.148450841$ \\
    \bottomrule
    \end{tabular}
    \label{tab:2d_3d}
\end{table}

\begin{appendix}

\section{Pointwise discretizations}
For a tetrahedron $K$ with faces $F_i$, write
\[
 V_F(K)=\{v\in H^1(K): \int_{F_i}v\,ds=0,\ i=1,\ldots,4\},
 \qquad V_{\mathrm{ECR}}(K)=\{v\in V_F(K):\int_Kv\,dx=0\}.
\]
The CR constant satisfies $C(K)=\lambda_1(K)^{-1/2}$, where
$\lambda_1(K)$ is the least eigenvalue of
\begin{equation}\label{app:eigen_VF}
 \int_K\nabla u\cdot\nabla v\,dx=\lambda\int_Kuv\,dx
 \quad(v\in V_F(K)),\qquad u\in V_F(K)\setminus\{0\}.
\end{equation}
The ECR problem uses $V_{\mathrm{ECR}}(K)$ instead.
The uniform coefficients $\kappa$ and $\kappa_{\mathrm{ECR}}$ are
the suprema of $C(K)/h_K$ and $C_{\mathrm{ECR}}(K)/h_K$,
respectively, where $h_K$ denotes the diameter.
\subsection{Polynomial lower bounds}\label{sec:spectral}

Spectral approximation on an arbitrary tetrahedron using generalized
Koornwinder polynomials is an efficient way to discretize
\eqref{app:eigen_VF}~\cite{JiaLiZhang2022,Koornwinder1975}.  Rapid convergence is expected for smooth eigenfunctions on fixed, nondegenerate shapes.  Let $\hat{K}$ be the reference
tetrahedron
\begin{align*}
  \hat{K}:=\bigl\{\hat{\bm x}=(\hat x_{1},\hat x_{2},\hat x_{3})\ :\
    0\le \hat x_{1},\hat x_{2},\hat x_{3},
    \hat x_{1}+\hat x_{2}+\hat x_{3}\le1\bigr\}.
\end{align*}
For $\bm\ell=(\ell_{1},\ell_{2},\ell_{3})\in\NN_{0}^{3}$, define the generalized Koornwinder basis functions by
\begin{align}\label{eq:koornwinder}
\begin{split}
  \hat \J_{\bm\ell}(\hat{\bm x})
  &=\J_{\ell_{1}}^{-1,-1}
      \Bigl(\frac{2\hat x_{1}}{1-\hat x_{2}-\hat x_{3}}-1\Bigr)
      (1-\hat x_{2}-\hat x_{3})^{\ell_{1}}\\
  &\quad\times
    \J_{\ell_{2}}^{2\ell_{1}-1,\ -1}
      \Bigl(\frac{2\hat x_{2}}{1-\hat x_{3}}-1\Bigr)(1-\hat x_{3})^{\ell_{2}}
    \J_{\ell_{3}}^{2\ell_{1}+2\ell_{2}-1,\ -1}
      \bigl(2\hat x_{3}-1\bigr),
\end{split}
\end{align}
This modal basis yields sparse stiffness and mass matrices~\cite{JiaLiZhang2022}.
Here $\J_n^{a,b}$ denotes the generalized Jacobi polynomial of degree
$n$ defined in~\cite[eqs.~(2.4)--(2.6)]{JiaLiZhang2022}.
Let
$F:\hat{K}\to K$ be the affine map onto the physical element and set
$\J_{\bm\ell}:=\hat\J_{\bm\ell}\circ F^{-1}$.  The spectral approximation
space of degree $M$ is
\begin{align}\label{eq:VFM}
  V_{F}^{M}(K)=\PP_M(K)\cap V_F(K)
  =\operatorname{span}\bigl\{\J_{\bm\ell}\ :\ |\bm\ell|\le M\bigr\}\cap V_{F}(K),
  \qquad M\in\NN_{0}.
\end{align}
Accordingly, the discrete problem reads: find $u_{M}\in V_{F}^{M}(K)\setminus\{0\}$ and
$\lambda_{M}>0$ such that
\begin{align}\label{eigen_VFM}
  \int_{K}\nabla u_{M}\cdot\nabla v_{M}\,dx
  =\lambda_{M}\int_{K}u_{M}v_{M}\,dx,
  \qquad\forall\, v_{M}\in V_{F}^{M}(K).
\end{align}
The eigenvalues of the discrete problem are denoted by $\lambda_{1,M}\le\lambda_{2,M}\le\cdots.$

  Since $V_{F}^{M}(K)\subset
V_{F}(K)$, the discretization is conforming and $\lambda_{1,M}$ is an upper
bound for $\lambda_1(K)$, whence
\begin{align}\label{CK_lower}
  C(K)\ \ge\ \frac{1}{\sqrt{\lambda_{1,M}}}\ =:\ \underline{C}(K).
\end{align}
\subsection{CR upper bounds}

For a complementary upper estimate we use a nonconforming eigenvalue
approximation.  Let $\T_n(K)$ be a conforming tetrahedral
subdivision of $K$ with $n$ subdivisions per edge and maximum subcell diameter $h$.
 Define the nonconforming space
\begin{align*}
  V_{F}^{n}(K)=\bigl\{\,v_{h}\ :\
   & v_{h}|_{T}\in\PP_{1}(T)\ \text{for every }T\in\T_{n}(K);\\
   & v_{h}\ \text{is continuous at the centroid of each interior face of }\T_{n}(K);\\
   & \textstyle\int_{F_{i}}v_{h}\,ds=0,\ i=1,2,3,4\,\bigr\}.
\end{align*}
The only boundary constraints are the four original face means.
The discrete problem is to find $u_h\in V_F^n(K)\setminus\{0\}$
and $\lambda_n^{\mathrm{CR}}>0$ such that
\begin{align}\label{eigen_VFh}
  \sum_{T\in\T_{n}(K)}\int_{T}\nabla u_{h}\cdot\nabla v_{h}\,dx
  =\lambda^{\mathrm{CR}}_{n}\int_{K}u_{h}v_{h}\,dx,
  \qquad\forall\, v_{h}\in V_{F}^{n}(K),
\end{align}
with eigenvalues $\lambda^{\mathrm{CR}}_{1,n}\le\lambda^{\mathrm{CR}}_{2,n}\le\cdots$.

We apply the projection estimate of~\cite[Thm.~2.1]{Liu2015} with
$V=V_F(K)$, $V^h=V_F^n(K)$ and the submesh CR interpolant $\Pi_h$.
Let $a_h$ denote the broken energy inner product.

\emph{(a) $\Pi_h$ maps $V_F(K)$ into $V_F^{n}(K)$.}  Each original
face $F_i$ is the union of the boundary faces $f$ of the submesh lying in
it, and $\Pi_h$ preserves the mean over every such $f$.  Hence
$\int_{F_i}\Pi_hu\,ds=\sum_{f\subset F_i}\int_f\Pi_hu\,ds
=\sum_{f\subset F_i}\int_fu\,ds=\int_{F_i}u\,ds=0$ for $u\in V_F(K)$.

\emph{(b) $a_h$ is an inner product on $V(h)=V_F(K)+V_F^{n}(K)$.}
If $w=u+v_h$ has vanishing broken gradient, then $w$ is constant on each
cell.  Across an interior face its jump equals the jump of $v_h$, which
is affine on the face and vanishes at the face centroid. A constant
jump with this property is zero.  Thus $w$ is constant on $K$, and its
zero means on the original faces give $w=0$.

\emph{(c) $\Pi_h$ is the $a_h$-orthogonal projection.}
Integration by parts on each subcell gives orthogonality, since
the test functions are affine and $\Pi_h$ preserves the face means.
For $u=u_c+v_h\in V(h)$, we have $u-\Pi_hu=u_c-\Pi_hu_c$.

\emph{(d) The constant $C_h$.}  For every cell $T$, the restriction of
$u_c-\Pi_hu_c$ to $T$ has zero mean on each face of $T$, so it belongs
to $V_F(T)$ and $\|u_c-\Pi_hu_c\|_{0,T}\le C(T)|u_c-\Pi_hu_c|_{1,T}$ by
the definition of $C(T)$. Summation gives the projection estimate
with $C_h=\max_{T\in\T_n(K)}C(T)$. By~\cite[Thm.~3.4]{Liu2015},
$C(T)\le0.3804\,h$. The bound for the first eigenvalue is therefore
\begin{align}\label{lambda1_LB}
  \lambda_1(K)\ \ge\ \frac{\lambda^{\mathrm{CR}}_{1,n}}{1+(0.3804\,h)^{2}\lambda^{\mathrm{CR}}_{1,n}},
  \qquad\text{hence}\qquad
  C(K)\ \le\ \sqrt{(\lambda^{\mathrm{CR}}_{1,n})^{-1}+(0.3804\,h)^{2}}
        \ =:\ \overline{C}(K).
\end{align}
The right-hand side decreases in $\lambda^{\mathrm{CR}}_{1,n}$, so it remains an
upper bound for $C(K)$ when $\lambda^{\mathrm{CR}}_{1,n}$ is replaced by any
certified lower bound $\underline\lambda$.  By the min--max principle,
such a bound follows from positive definiteness of the discrete pencil
$S_n-\underline\lambda M_n$ restricted to $V_F^{n}(K)$.

\section{Computational details}
\label{app:computations}

Experiments 1 and 2 cover calibration and exploratory sampling.
Experiments 3 and 4 describe the complete CR covers for the star and
path families. Experiment 5 gives the ECR bounds. Zero angles occur
only as box endpoints. The reference shapes in Experiments 1--4
are nondegenerate and have unit diameter.

For the star $K_{\bm\theta}$, the edges $AB$, $AC$ and $AD$ have
unit length. Write $\bm\theta=(\alpha,\beta,\gamma)$ with
$\alpha=\angle BAC$, $\beta=\angle BAD$ and $\gamma=\angle CAD$.
We have
$\bm\theta\in\Theta_{\mathcal S}$ if
$0<\alpha\le\beta\le\gamma\le\pi/3$ and $\gamma<\alpha+\beta$.
The matrix $G(\bm\theta)$ is the Gram matrix of the three vectors
from $A$. The cover may use the reverse ordering of the angles
because the vertices can be relabeled.

For the unit path $A$--$B$--$C$--$D$, write
$\theta_1=\angle ABC$, $\theta_2=\angle BCD$ and $\varphi$ for
the dihedral angle about $BC$. Its upper limit is
$\varphi_{\max}=\arccos(\tan(\theta_1/2)\tan(\theta_2/2))$. Set
\begin{equation}\label{app:eq:path-gram-coordinates}
 x=\cos\theta_1,\quad y=\cos\theta_2,\quad
 z=xy-\sin\theta_1\sin\theta_2\cos\varphi .
\end{equation}
The Gram matrix of the directed edges $AB,BC,CD$ is
\begin{equation}\label{app:eq:path-gram}
 \mathcal G_{\mathcal P}(x,y,z)=
 \begin{pmatrix}1&-x&z\\-x&1&-y\\z&-y&1\end{pmatrix}.
\end{equation}
For a reference shape with Gram matrix $G_0$ and
$C(K_0)\le U_0$, the corner test for a target $t$ is
\begin{equation}\label{app:eq:gram-box-test}
 (t/U_0)^2G_0-G_{\bm v}\succeq0
 \quad\text{for each corner matrix }G_{\bm v}.
\end{equation}

\subsection{Pointwise bounds}\label{subsec:pointwise-impl}

\paragraph{Upper bound.}
The Crouzeix--Raviart bound~\eqref{lambda1_LB} is evaluated on the mesh
obtained from $K$ by five uniform red refinements: $n=32$ cells per edge,
$n^3=32768$ tetrahedra and $2n^3+2n^2-4=67580$ degrees of freedom after
the four face constraints. In each refinement the inner octahedron is
split along the diagonal that is shortest in the physical metric, so the
cells stay well shaped on flat elements. The $n^2$ boundary faces inside
one original face have equal area, so each face constraint is an
unweighted sum of degrees of freedom and the constrained space has an
exact integer basis. A floating-point eigenvalue $\tilde\lambda$ is
computed first. The candidate $\underline\lambda=(1-\rho)\tilde\lambda$,
with $\rho$ starting at $10^{-4}$, is accepted only if the constrained
pencil $S_n-\underline\lambda M_n$ is proved positive definite; otherwise
$\rho$ is increased. The bound is
\begin{equation}\label{eq:exp-verified-upper}
 U_n=\operatorname{up}\sqrt{
      \underline\lambda^{-1}+(0.3804\overline{h})^2},
\end{equation}
where $\overline{h}$ is an upper bound for the largest cell
diameter.

To certify positive definiteness of the constrained pencil $A$,
we form its interval midpoint $A_{\rm mid}$ and compute a sparse
Cholesky factor $\widehat L$ of the shifted matrix
$A_{\rm mid}-\tau I$, where $\tau>0$. The factor is accepted only if
\begin{equation}\label{eq:exp-cholesky-model}
 \tau>
 e_{\rm in}
 +\gamma_{d_h+1}
   \bigl\lVert\,|\widehat L|\,|\widehat L|^{\mathsf T}\bigr\rVert_\infty
 +e_{\rm uf},
 \qquad
 \gamma_k=\frac{ku}{1-ku},\quad u=2^{-53}.
\end{equation}
Here $d_h$ is the matrix dimension, $e_{\rm in}$ bounds the input
uncertainty and the rounding error in forming the shifted matrix,
and $e_{\rm uf}$ accounts for underflow. The absolute values of
$\widehat L$ are taken entrywise. The right-hand side is evaluated
with upward rounding and bounds the spectral norm of the symmetric
error $E$ in
\[
 A=\widehat L\widehat L^{\mathsf T}+\tau I+E.
\]
Thus \eqref{eq:exp-cholesky-model} implies
$\lambda_{\min}(A)\ge\tau-\lVert E\rVert_2>0$.

\paragraph{Lower bound.}
We use the generalized Koornwinder basis from
Section~\ref{sec:spectral} with degree at most $M$ and parameters
$(-1,-1,-1,-1)$. The four face-average constraints are
imposed exactly to obtain an equivalent generalized eigenvalue problem
on $\PP_M(K)\cap V_F(K)$. The reference mass and gradient integrals are
evaluated exactly, and the inverse vertex Gram matrix is enclosed by
interval arithmetic. By the min--max principle, a certified upper
bound $\overline{\lambda}_{1,M}$ for the smallest discrete eigenvalue
gives a lower bound for $C(K)$. Then  $L_M$ is obtained by rounding
$(\overline{\lambda}_{1,M})^{-1/2}$ downward.  We use $M=10$  in
Experiments~2--4.

\paragraph{Arithmetic and replay.}
The accompanying Julia programs use VFEM.jl~\cite{VFEM} for
tetrahedral face connectivity and IntervalArithmetic.jl for
enclosing the reference geometry and finite element matrices.
The constrained CR and ECR eigenvalue thresholds are verified
with Veigs.jl~\cite{Veigs}, with a shifted sparse Cholesky residual
check used when needed. The cover replay verifies the reference
thresholds, the corner Gram-matrix comparisons, and the exclusion
tests on the recorded subdivision trees. The reported CR calibration
upper bound for P5 is also verified using the global CR bound
from the complete covers in the subcell correction. For the
Koornwinder lower bounds, the replay checks the face moments
and, for ECR, the cell moment, and encloses the Rayleigh quotient
of the stored admissible polynomial. This verification is
independent of the floating-point Ritz solve.

\subsection{Experiment 1: calibration}
\label{subsec:paper-calibration}

Table~\ref{tab:paper-shapes} lists eleven test cases. S1 and P1 are the
same regular tetrahedron in the two families.
P6 lies $10^{-7}$ degrees
inside the cap $|AD|=1$.

\begin{table}[pos=!htbp]
\centering\small
\caption{Test shapes for the calibration (angles in degrees).}
\label{tab:paper-shapes}
\begin{tabular}{clcl}\toprule
Case & Family & Angles & Feature\\\midrule
S1 & Star & $(60,60,60)$ & Regular\\
S2 & Star & $(30,30,30)$ & Symmetric\\
S3 & Star & $(15,15,15)$ & Small equal angles\\
S4 & Star & $(20,35,45)$ & Asymmetric\\
S5 & Star & $(15,30,44.9)$ & Nearly flat\\
P1 & Path & $(60,60,\arccos\frac13)$ & Regular\\
P2 & Path & $(45,45,60)$ & Symmetric\\
P3 & Path & $(15,15,60)$ & Small face angles\\
P4 & Path & $(15,60,60)$ & Asymmetric\\
P5 & Path & $(45,45,5)$ & Nearly flat\\
P6 & Path & $(30,45,\varphi_{\max}-10^{-7})$ & Near $|AD|=1$\\\bottomrule
\end{tabular}
\end{table}

\begin{figure}[pos=!htbp]
\includegraphics[width=\linewidth]{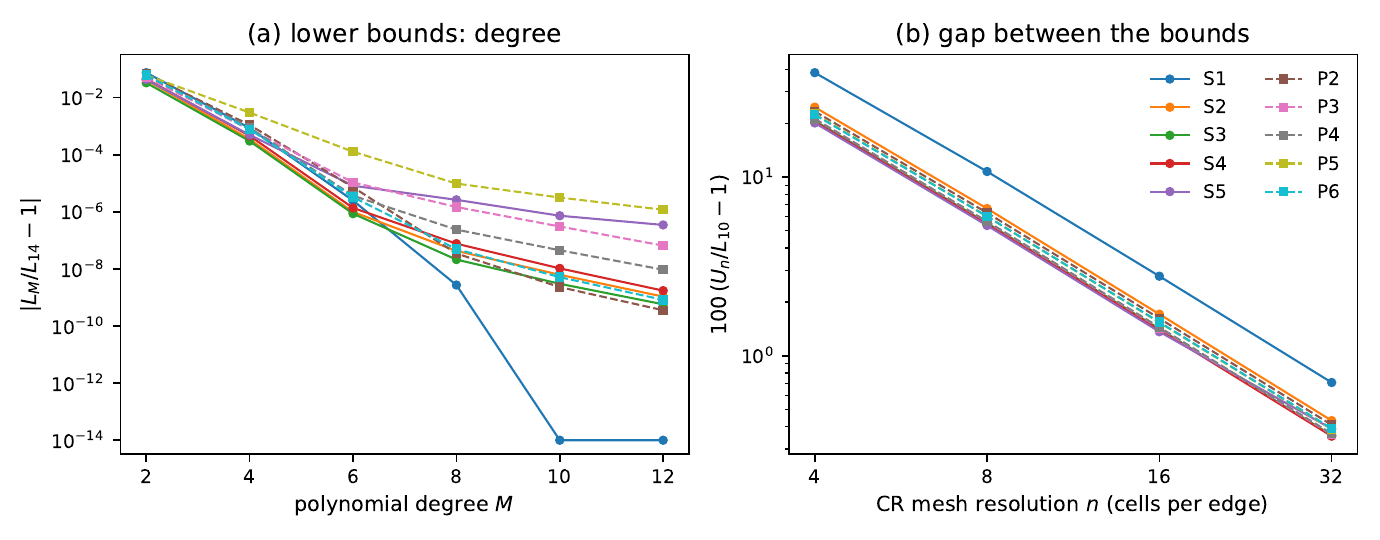}
\caption{Experiment 1. (a) Change of the certified lower bound with the
degree, relative to $M=14$; differences below $10^{-14}$ are displayed
at the plot floor. (b) Relative gap between the recorded CR upper-bound
series $U_n$ and the recalculated $L_{10}$, displayed to the precision
of the archived plot. P1 coincides with S1 and is not shown.}\label{fig:paper-calibration}
\end{figure}

Figure~\ref{fig:paper-calibration}(a) compares the certified lower
endpoints for $M=2,4,6,8,10,12$ with the value at $M=14$. Define the relative change using the
$M=14$ value as reference. At $M=10$ this change is below $10^{-6}$ for
all test shapes except P5, where the relative difference from the $M=14$ lower bound is about $3.17\times10^{-6}$.
Figure~\ref{fig:paper-calibration}(b) compares the recomputed $L_{10}$ with
the recorded CR upper-bound series for $n=4,8,16,32$ at plotting
precision. Table~\ref{tab:paper-selected} gives the comparison at
$n=32$ using the recorded upper endpoints. The largest gap
$100(U_{32}/L_{10}-1)$ is $0.708\%$ when rounded upward to three decimals.
We therefore use $M=10$ for the CR sampling below.

\begin{table}[pos=!htbp]
\centering\small
\caption{Certified enclosures with $M=10$ and $n=32$. The Koornwinder lower bounds were recomputed;
the CR upper bounds are from the recorded $n=32$ calculations.
Lower bounds are rounded down, upper bounds and gaps up.}\label{tab:paper-selected}
\begin{tabular}{cccc}\toprule
Case & $L_{10}$ & $U_{32}$ & Gap (\%)\\\midrule
S1 & 0.144452204 & 0.145474546 & 0.708\\
S2 & 0.153764075 & 0.154430138 & 0.434\\
S3 & 0.157794817 & 0.158360779 & 0.359\\
S4 & 0.152035576 & 0.152574535 & 0.355\\
S5 & 0.153039160 & 0.153635173 & 0.390\\
P1 & 0.144452204 & 0.145474546 & 0.708\\
P2 & 0.137274154 & 0.137837340 & 0.411\\
P3 & 0.145700931 & 0.146229318 & 0.363\\
P4 & 0.147394605 & 0.147933792 & 0.366\\
P5 & 0.138418891 & 0.138956743 & 0.389\\
P6 & 0.141471256 & 0.142024873 & 0.392\\
\bottomrule\end{tabular}
\end{table}

\subsection{Experiment 2: sampling both families}
\label{subsec:paper-scan}

We computed the lower bound $L_{10}$ for
47 star and 113 path tetrahedra. The samples include 34 ordered
feasible star angle triples and 21 ordered pairs of path face angles
from $\{10^\circ,20^\circ,\ldots,60^\circ\}$. For each path pair,
we took $\varphi/\varphi_{\max}\in\{0.2,0.4,0.6,0.8,1\}$.
We also included the stars $(\varepsilon,\varepsilon,\varepsilon)$
and $(\varepsilon,1.5\varepsilon,2\varepsilon)$ and the paths
$(\varepsilon,\varepsilon,60^\circ)$ for
$\varepsilon\in\{1^\circ,2.5^\circ,5^\circ,7.5^\circ,15^\circ\}$.
Six additional samples were included: the stars $(15,15,29.9)$,
$(15,30,44.9)$ and $(30,30,59.9)$, and the paths $(15,15,5)$,
$(15,60,5)$ and $(45,45,5)$, with all angles in degrees.

\begin{figure}[pos=!htbp]\centering
\includegraphics[width=.8\linewidth]{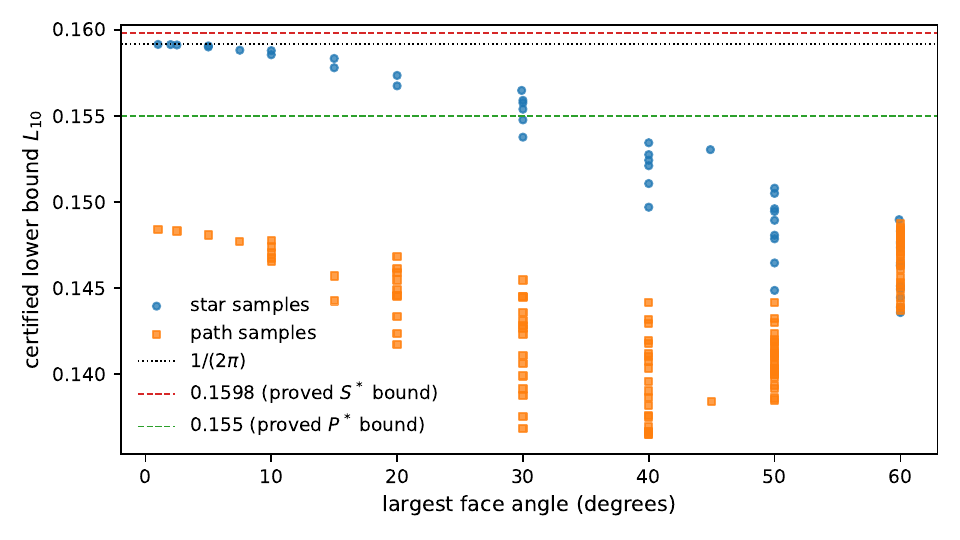}
\caption{Experiment 2: certified Koornwinder lower bounds against
the largest face angle, $\max(\alpha,\beta,\gamma)$ for stars and
$\max(\theta_1,\theta_2)$ for paths.}\label{fig:paper-comparison}
\end{figure}

Figure~\ref{fig:paper-comparison} plots $L_{10}$ against the largest
face angle. Along both small-angle star sequences, $L_{10}$ increases
as $\varepsilon$ decreases. The largest sampled star lower bound is
$0.159148882$ at $(1^\circ,1^\circ,1^\circ)$, close to $1/(2\pi)$.
Among the path samples with $\max(\theta_1,\theta_2)=60^\circ$,
the lower bounds range from about $0.14372$ to $0.14874$, showing
variation of the constant even when the largest face angle is fixed.
The largest
sampled path lower bound is $0.148735622$, attained at
$(30^\circ,60^\circ,0.2\varphi_{\max})$.
Table~\ref{tab:paper-scan} lists the shape with the largest lower
bound in each family and its corresponding certified CR upper bound.

\begin{table}[pos=!htbp]
\centering\small
\caption{Largest sampled lower endpoint in each family and the
corresponding recorded upper endpoint (angles in degrees).}
\label{tab:paper-scan}
\begin{tabular}{cccc}\toprule
Family & Shape & $L_{10}$ & $U_{32}$\\\midrule
Star & $(1,1,1)$ & 0.159148882 & 0.160474254\\
Path & $(30,60,16.220114)$ & 0.148735622 & 0.149263401\\
\bottomrule
\end{tabular}
\end{table}

\subsection{Experiment 3: cover of the star family}
\label{subsec:paper-coverage}

We cover the root box $[1/2,1]^3$ in the star Gram coordinates
$(a,b,c)=(\cos\alpha,\cos\beta,\cos\gamma)$. By relabeling the
vertices, we restrict the search to $a\le b\le c$. To certify a box,
we seek a reference tetrahedron whose Gram matrix dominates the
Gram matrices at all corners of the box. If no such reference is
found and the box cannot be excluded, we bisect one of its longest
sides and repeat the procedure on the two subboxes.

\begin{figure}[pos=!htbp]\centering
\includegraphics[width=\linewidth]{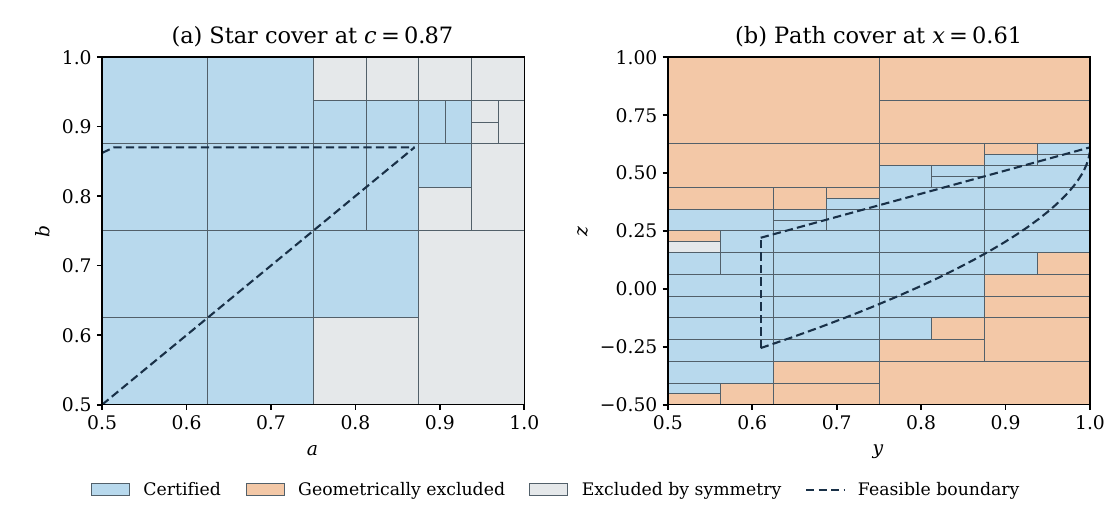}
\caption{Slices of the CR Gram-box covers on the symmetry-reduced
domains. (a) Star cover at $c=0.87$ in $(a,b,c)$ coordinates.
(b) Path cover at $x=0.61$ in $(x,y,z)$ coordinates.
The dashed lines mark the boundaries of the feasible sections.
Certified boxes give bounds on their feasible parts.}
\label{fig:star-path-covers}
\end{figure}

The cover uses 165 reference tetrahedra and has 232 certified leaves,
13 geometrically excluded leaves, and 86 leaves excluded by symmetry.
There are no unresolved leaves. The last 66 certified leaves near
the needle corner use an equal-angle reference with a submesh of
$n=32$ subdivisions per edge.
Figure~\ref{fig:star-path-covers}(a) shows a slice of the cover.

\begin{figure}[pos=!htbp]\centering
\includegraphics[width=.8\linewidth]{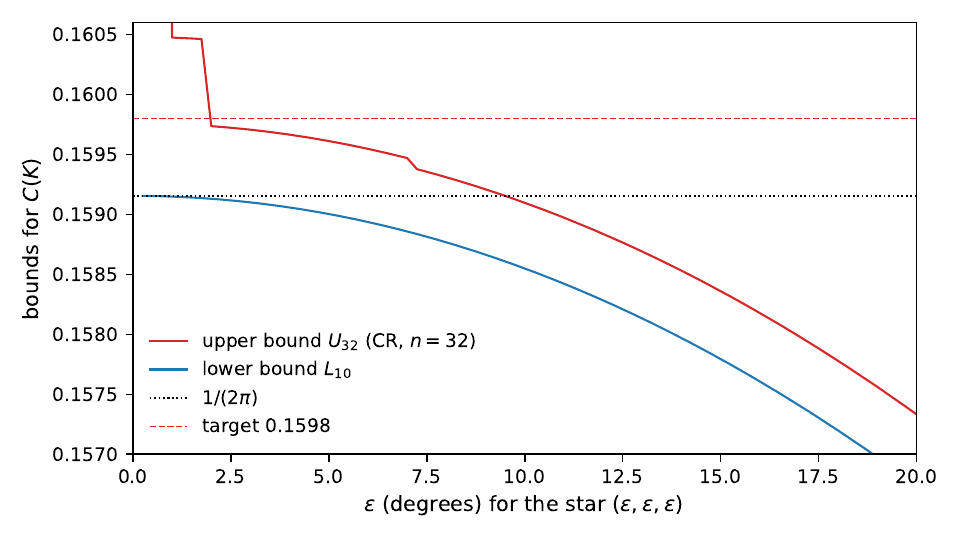}
\caption{Koornwinder lower bounds and CR upper bounds along the equal-angle stars
$(\varepsilon,\varepsilon,\varepsilon)$.}
\label{fig:zero-diagonal}
\end{figure}

Figure~\ref{fig:zero-diagonal} shows the pointwise Koornwinder lower
bounds $L_{10}$ and the pointwise Crouzeix--Raviart upper bounds $U_{32}$
for the equal-angle star tetrahedra
$K_{(\varepsilon,\varepsilon,\varepsilon)}$. It is observed that  the direct upper bound $U_{32}$ exceeds the target $0.1598$ at the sampled angles below
$2^\circ$.
As $\varepsilon$ decreases and the tetrahedron approaches degeneracy,
the positive-definiteness test requires a larger relative backoff $\rho$
in the eigenvalue certificate. This reduces the certified eigenvalue
lower bound and raises $U_{32}$, producing the steps in the upper curve.

For a separate estimate on the angular corner box, we take the star
tetrahedron with angles $(2.5^\circ,2.5^\circ,2.5^\circ)$ as $K_0$.
The CR computation on $K_0$ gives a certified upper bound
$U_0\approx 0.159722686$. Applying the Gram-matrix corner
test~\eqref{app:eq:gram-box-test} with this reference yields
$
C(K_{\boldsymbol\theta})\le 0.1598
$
for every feasible nondegenerate star tetrahedron with
$\boldsymbol\theta\in[0^\circ,1.875^\circ]^3$.
This uniform bound is sharper than the direct CR upper bounds at the
sampled points in this box and also applies to shapes with unequal angles.

Let $C_*^0$ denote the limit as $\delta\downarrow0$ of the
supremum on the left of~\eqref{eq:exp-zero-remainder}.
Set $\bm e=(1,1,1)^{\tr}$, $J=\bm e\bm e^{\tr}$ and
$c_0=\cos\varepsilon_0$. A symmetric
reference with angle $\varepsilon_0$ has Gram matrix
$G_0=(1-c_0)I+c_0J$. For $0\le\alpha,\beta,\gamma\le\delta$ one has
$\|G(\bm\theta)-J\|_2\le2(1-\cos\delta)$, while
$J\preceq3G_0/(1+2c_0)$ and $I\preceq G_0/(1-c_0)$. Hence
\begin{equation}\label{eq:exp-zero-remainder}
 \sup_{\bm\theta\in[0,\delta]^3\cap\Theta_{\mathcal S}}
 C(K_{\bm\theta})
 \le U_0\sqrt{\frac{3}{1+2c_0}+
                   \frac{4\sin^2(\delta/2)}{1-c_0}}.
\end{equation}
With $\varepsilon_0=2.5^\circ$ and $U_0=0.15972268559737696$, letting
$\delta\to0$ gives
\begin{equation}\label{eq:exp-uniform-limsup}
 C_*^0\le\operatorname{up}\left(U_0\sqrt{\frac3{1+2c_0}}\right)
 \le0.159774 .
\end{equation}
The limit exists by monotonicity of the suprema as the boxes shrink.
The altitude bound $C(K)\ge\max_A H_A/(2\pi)$ from the main paper
gives $C_*^0\ge1/(2\pi)$ along the collapsing equal-angle stars.

\subsection{Experiment 4: cover of the path family}
\label{subsec:path-full-cover}

The spectral calculation gives $L_{10}=0.148934768881$ at the
path witness $(30^\circ,60^\circ,\varphi_{\max}/16)$.
Reversing the chain exchanges $\theta_1$ and $\theta_2$ and keeps
$\varphi$ fixed, so the same certified bound applies to the reversed
labeling.

We represent each path shape by the chain-edge Gram matrix
$\mathcal G_{\mathcal P}(x,y,z)$ in~\eqref{app:eq:path-gram}.
For a nondegenerate shape, an edge matrix $L_K$ with rows
$\bm e_1^{\tr},\bm e_2^{\tr},\bm e_3^{\tr}$ can be obtained from
$L_KL_K^{\tr}=\mathcal G_{\mathcal P}(x,y,z)$ by Cholesky factorization.
For a reference tetrahedron already given
by its labeled vertices, $G_0$ is formed directly from the ordered
differences $B_0-A_0$, $C_0-B_0$, and $D_0-C_0$.

The root box in the chain-edge Gram coordinates is
$[1/2,1]^2\times[-1/2,1]$. By reversing the chain, we restrict
the search to $x\le y$. To certify a box, we seek a reference
tetrahedron whose Gram matrix dominates
$\mathcal G_{\mathcal P}(\bm v)$ at every corner $\bm v$ of the box.
If no such reference is found and the box cannot be excluded,
we bisect one of its longest sides and repeat the procedure on
the two subboxes.
A box is excluded if $z_->x_++y_+-1$, or if there is a common
nonzero vector along which every corner Gram matrix has a
nonpositive quadratic form. If $z_-=x_++y_+-1$, the condition
$z\le x+y-1$ leaves only the corner $(x_+,y_+,z_-)$. We check
whether its Gram matrix is positive definite and, if so, seek
a reference tetrahedron whose Gram matrix dominates it.

The cover uses 179 reference tetrahedra and has 203 certified leaves,
including 18 leaves certified by the single-corner test. There are
92 geometrically excluded leaves and 30 leaves excluded by symmetry,
with no unresolved leaves. The reference eigenvalue certificates
and the corner inequalities give $P^*\le0.155$, where $P^*$ denotes
the supremum of $C(K)$ on the unit-diameter path family.
Figure~\ref{fig:star-path-covers}(b) shows a slice of the cover.

\subsection{Experiment 5: certified bounds for the ECR constant}
\label{subsec:ecr-computations}

For a fixed tetrahedron $K$, we denote the ECR bounds by $L_M$ and
$U_n$, so that $L_M\le C_{\mathrm{ECR}}(K)\le U_n$. The spectral
calculation uses the Koornwinder basis of degree at most $M$ and
imposes the four face-average constraints and the cell-average
constraint defining $V_{\mathrm{ECR}}(K)$. An admissible polynomial obtained
from the constrained Ritz problem gives the certified lower bound.
For the upper bound, we solve the constrained ECR eigenproblem on
a uniformly refined submesh with $n$ subdivisions per edge. The
projection estimate of~\cite[Thm.~2.1]{Liu2015} combines
the certified discrete eigenvalue lower bound with a bound for the
subcell interpolation error. In these pointwise calculations we
use $\kappa_{\mathrm{ECR}}\le\kappa\le0.1598$ for the subcell estimate.

Table~\ref{tab:ecr-pointwise} reports the pointwise results. It uses
$(a,b,c)=(\cos\alpha,\cos\beta,\cos\gamma)$ for stars and the
chain-edge coordinates $(x,y,z)$ of~\eqref{app:eq:path-gram-coordinates}
for paths. The nearly flat cases ES3 and EP2 represent the same
tetrahedron under different vertex labels. Their spectral lower
bounds coincide to the displayed precision. The submesh upper
bounds depend on the subdivision and the eigenvalue certificate.

\begin{table}[pos=!htbp]
\centering\small
\caption{Pointwise ECR bounds for five unit-diameter tetrahedra.
Lower endpoints are rounded down and upper endpoints are
rounded up. A dash denotes an uncomputed entry.}
\label{tab:ecr-pointwise}
\setlength{\tabcolsep}{3pt}
\begin{tabular}{clccccc}
\toprule
Case & Gram coordinates & $L_6$ & $L_8$ & $U_4$ & $U_8$ & $U_{16}$\\
\midrule
ES1 (regular)      & $(1/2,1/2,1/2)$       & 0.133952 & 0.133954 & 0.1541 & 0.1393 & 0.1354\\
ES2 (equal angles) & $(63/64,63/64,63/64)$ & 0.110809 & 0.110943 & 0.1281 & 0.1156 & --\\
ES3 (nearly flat)  & $(1/2,1/2,255/256)$   & 0.142994 & 0.142995 & 0.1554 & 0.1465 & 0.1441\\
EP1 (interior)     & $(3/4,3/4,3/8)$       & 0.123690 & 0.123698 & 0.1350 & 0.1268 & --\\
EP2 (nearly flat)  & $(1/2,255/256,127/256)$ & 0.142994 & 0.142995 & 0.1554 & 0.1466 & --\\
\bottomrule
\end{tabular}
\end{table}

Consider the tetrahedra with vertices $(0,0,0)$, $(1,0,0)$ and
$(1/2,\sqrt{3/4-\varepsilon^2},\pm\varepsilon)$ for $0<\varepsilon\le1/2$.
As $\varepsilon\downarrow0$, the limiting constrained calculation
gives the certified lower bound $0.143057208$ for both families.
For the upper bound,
the star and path root boxes are $[1/2,1]^3$ and
$[1/2,1]^2\times[-1/2,1]$, respectively. We subdivide them in Gram
coordinates and use vertex relabeling to restrict the search to
$a\le b\le c$ and $x\le y$. To certify a box, we find a reference
whose Gram matrix dominates each corner Gram matrix in the
positive semidefinite order. If the path condition $z\le x+y-1$
leaves a single corner of a box, the comparison is needed only
at that corner if its Gram matrix is positive definite. The
completed covers have no unresolved boxes. The upper bound
$0.1485$ is used as the target during the construction of both
covers.

For each reference $j$, we certify a lower bound
$\underline\lambda_j^{\mathrm{ECR}}$ for the first discrete ECR eigenvalue
and bound the largest subcell diameter by $h_j$. Over both
reference lists, $\max_j h_j^2<0.082655$. The ECR projection
estimate and the complete covers yield
\[
 \kappa_{\mathrm{ECR}}^2\le\mu,\qquad
 \mu:=\max_j\frac{(\underline\lambda_j^{\mathrm{ECR}})^{-1}}{1-h_j^2},
\]
where the maximum is over both reference lists. We substitute
$\mu$ into the reference estimates and, for each family, take
\[
 \max_{j}
 \sqrt{(\underline\lambda_j^{\mathrm{ECR}})^{-1}+\mu h_j^2}.
\]
The upward-rounded upper bounds are $0.148450841$ for the star
family and $0.148450342$ for the path family. Together with the
common lower bound, these give the enclosures and cover counts
in Table~\ref{tab:ecr-cover-summary}. The accompanying certificate
archive contains the trial polynomial, reference eigenvalue
thresholds and cover records.

\begin{table}[pos=!htbp]
\centering\small
\caption{Certified ECR family bounds and cover statistics.
Reference counts are listed for $n=4,8,16$, respectively.
Excluded leaves are infeasible or outside the symmetry-reduced
domain.}
\label{tab:ecr-cover-summary}
\setlength{\tabcolsep}{3pt}
\begin{tabular}{lcccrr}
\toprule
Family & Lower bound & Upper bound & References & Certified & Excluded\\
\midrule
Star & 0.143057208 & 0.148450841 & $(0,68,2)$ & 1227 & 165\\
Path & 0.143057208 & 0.148450342 & $(5,56,66)$ & 850 & 315\\
\bottomrule
\end{tabular}
\end{table}

\end{appendix}
\printcredits



\end{document}